\documentclass[preprint,12pt,authoryear]{elsarticle}

\usepackage[utf8]{inputenc}
\usepackage[a4paper,top=2cm,bottom=2cm,left=2cm,right=2cm]{geometry}
\usepackage[T1]{fontenc}
\usepackage{lmodern}
\usepackage{amsmath,amssymb}
\usepackage{booktabs}
\usepackage{array}
\usepackage{longtable}
\usepackage{graphicx}
\usepackage{algorithm}
\usepackage[noend]{algpseudocode}
\usepackage{xcolor}
\usepackage{pdflscape}
\usepackage[hidelinks]{hyperref}
\makeatletter
\def\ps@pprintTitle{%
  \let\@oddhead\@empty\let\@evenhead\@empty
  \let\@oddfoot\@empty
  \let\@evenfoot\@oddfoot}
\makeatother

\newcommand{\Nb}{N_{1}}
\newcommand{\Nc}{N_{2}}
\newcommand{\lexgt}{\succ}

\algrenewcommand\algorithmiccomment[1]{\hfill{\small\textit{#1}}}

\begin{document}

\begin{frontmatter}

\title{A memory-efficient general variable neighborhood search for the fair max--min diversity problem}

\author[raf]{Luka Maslenjak\corref{cor1}}
\ead{lmaslenjak@raf.rs}
\cortext[cor1]{Corresponding author}
\author[raf,mi]{Dragan Uro\v{s}evi\'c}
\affiliation[raf]{organization={School of Computing, Union University},
  city={Belgrade}, country={Serbia}}
\affiliation[mi]{organization={Mathematical Institute of the Serbian Academy of Sciences and Arts},
  city={Belgrade}, country={Serbia}}

\begin{abstract}
The fair max--min diversity problem asks for $k$ elements of a set such that the smallest distance between two chosen elements is as large as possible, while the number of elements taken from each group of a given partition stays within prescribed bounds. The best metaheuristics published so far store three $n\times n$ matrices, which limits them to about $10^4$ elements on ordinary hardware. We propose a general variable neighborhood search (GVNS) whose memory grows linearly with $n$. Its local search explores two swap neighborhoods, one within a group and one between groups, removes only the elements that determine the objective value, and evaluates moves incrementally with early rejection. Solutions are compared by the sorted vector of nearest-neighbor distances, which lets the search move across the plateaus of the max--min objective, and a stalled run restarts from a perturbed copy of its best solution. On 80 synthetic benchmark instances GVNS finds better best values than the probabilistic tabu search PTS1 on 24 instances and a worse one on a single instance. Compared with the results that the authors of the state-of-the-art Advanced-PTS published in their repository, GVNS finds a better best value on 19 of the 95 benchmark instances and a worse one on nine, a statistically significant difference. The advantage of GVNS grows with the size of the instances: Advanced-PTS is more stable from run to run on instances with up to 1000 elements, the two methods are statistically indistinguishable with 10{,}000 elements, and on the real-world Adult instances with 48{,}842 elements GVNS is significantly better in best, average and worst values, reaches its best solutions faster, and improves the best known values of ten of the 15 instances. With $n=10{,}000$ GVNS needs 5\,MB of memory instead of 1.5\,GB. It solves the 15 Adult instances with 48{,}842 elements and 40 new instances with 50{,}000 and 100{,}000 elements on a laptop with less than 70\,MB, where the tabu search codes would need 35 to 149\,GB, and its results are 13\% better than those of the scalable approximation algorithm FMMD-S on Adult and 25\% better on the new instances. An ablation study shows that the restart mechanism is responsible for the gain in robustness.
\end{abstract}


\end{frontmatter}

\section{Introduction}\label{sec:intro}

Diversity problems ask for a subset of a given set whose elements are as different from each other as possible. The elements are described by a number of attributes, differences are measured by a distance computed from these attributes, and the quality of a subset is a function of the pairwise distances between its elements. In the simplest case the attributes are coordinates of points in the plane; in general they can be any numeric features of the objects being modeled, for example the answers of a person in a census survey. The two oldest and best studied variants are the maximum diversity problem, which maximizes the sum of all pairwise distances in the subset \citep{Kuo1993}, and the max--min diversity problem (MMDP), also called the $p$-dispersion problem, which maximizes the smallest pairwise distance \citep{Kuby1987,Erkut1990}. Both models are used to locate facilities that must not be close to each other, to build diverse groups of people, and to select a representative subset of a large data set. A recent overview of models, applications and methods is given by \citet{Marti2022}.

When the elements are people, or records that describe people, a diverse subset can still be unbalanced. If the data come in groups defined by a sensitive attribute such as sex or race, a subset chosen only by distance may contain many members of one group and few or none of another. \citet{Moumoulidou2021} added fairness to the max--min model by fixing the number of elements taken from each group, and later work allowed this number to lie between a lower and an upper bound \citep{Zheng2026}. We call this model the fair max--min diversity problem (FMMD). Viewed as a location model, FMMD is the $p$-dispersion problem in which the candidate sites are divided into groups, for example by region or type, and each group must receive a number of facilities within prescribed bounds. It also arises in data summarization where no group may be ignored \citep{Celis2018,Kleindessner2019} and in the selection of results or candidates that must cover all groups.

FMMD contains the MMDP as a special case and is therefore NP-hard \citep{Erkut1990,Ravi1994}. Exact methods are limited to small instances: the exact algorithm FMMD-E of \citet{Wang2023b} solves the synthetic benchmark instances with up to 1000 elements but none with 10{,}000 \citep{Zheng2026}. Most of the existing work comes from the database and theory communities and proposes approximation algorithms with provable guarantees \citep{Moumoulidou2021,Addanki2022,Wang2022,Wang2023a,Wang2023b,Kurkure2024}. These algorithms are fast, but in practice their solutions are far from the best known ones; for the scalable algorithm FMMD-S the gap is between 9.7\% and 17.1\% on average, depending on the instance size \citep{Zheng2026}. \citet{Zheng2026} designed the first metaheuristics for the problem, a GRASP and several probabilistic tabu searches, of which Advanced-PTS gives the best results published so far.

The public implementations of these tabu searches keep the distance matrix, a tabu matrix and a frequency matrix, each of size $n\times n$. For the instances with $n=10{,}000$ this is about 1.5\,GB, and for the Adult data set with $n=48{,}842$, the largest instance set in the literature, it is 35.5\,GB, which is more than an ordinary computer has. Real data sets are often larger still. A method whose memory grows linearly with $n$ is therefore needed, and it should not give up much of the solution quality of the matrix-based methods.

Variable neighborhood search (VNS) \citep{Mladenovic1997,Hansen2019} is a natural candidate. It has a good record on related dispersion and diversity problems \citep{Mladenovic2016,Brimberg2017,Mladenovic2022,LozanoOsorio2022,Radanovic2025}, it has few parameters, and its components can be implemented with small data structures. As far as we know, VNS has not yet been applied to FMMD. The group bounds also suggest two neighborhoods in a natural way: swaps that keep the number of elements in every group, and swaps that move one place from one group to another.

The contributions of the paper are the following.
\begin{itemize}
\item We propose a GVNS for FMMD whose local search is a variable neighborhood descent over two swap neighborhoods, within groups and between groups, that never leave the feasible region. Only critical elements, those that belong to a closest pair, are considered for removal, and moves are evaluated incrementally with early rejection.
\item Solutions are compared lexicographically by the sorted vector of nearest-neighbor distances. The first entry is the objective value, and the remaining entries guide the search across the large plateaus of the max--min objective.
\item Distances are computed from the attributes when needed and never stored, so the memory is $O(nD)$ for $n$ elements with $D$ attributes. We measure it and show that GVNS solves instances with $10^5$ elements in less than 70\,MB.
\item Two mechanisms act when a run stalls: the upper limit of the shaking size grows, and the working solution is restarted from a perturbed copy of the best one. An ablation study shows that the restart is responsible for the gain in average and worst values, while the adaptive shaking has no measurable effect.
\item We compare GVNS instance by instance with PTS1 on the 80 synthetic benchmark instances, with the published results of Advanced-PTS on all 95 benchmark instances, with FMMD-S on the 15 Adult instances, and with FMMD-S and a fair greedy algorithm on 40 new instances with 50{,}000 and 100{,}000 elements. GVNS is significantly better than Advanced-PTS on the real-world Adult instances and improves the best known values of 13 benchmark instances.
\end{itemize}

The rest of the paper is organized as follows. Section~\ref{sec:problem} defines the problem and reviews related work. Section~\ref{sec:gvns} describes the proposed GVNS. Section~\ref{sec:exp} presents the computational experiments, Section~\ref{sec:disc} discusses the results, and Section~\ref{sec:concl} concludes the paper.

\section{Problem definition and related work}\label{sec:problem}

\subsection{Problem statement}

Let $V=\{1,\dots,n\}$ be a set of elements, $d_{ij}\ge 0$ the distance between elements $i$ and $j$, and $V_1,\dots,V_m$ a partition of $V$ into $m$ groups. For each group $c$ we are given bounds $l_c\le u_c$, and $k$ is the number of elements to choose. FMMD reads
\begin{align}
\max_{S\subseteq V}\quad & f(S)=\min_{i,j\in S,\; i\neq j} d_{ij} \label{eq:obj}\\
\text{s.t.}\quad & |S| = k, \label{eq:card}\\
& l_c \le |S\cap V_c| \le u_c, \qquad c=1,\dots,m. \label{eq:fair}
\end{align}
We call $f(S)$ the diversity of $S$. As in \citet{Wang2023a} and \citet{Zheng2026}, we use equal representation in all experiments, $l_c=\lfloor k/m\rfloor$ and $u_c=\lceil k/m\rceil$ for every group. When $m$ divides $k$ the two bounds coincide and every feasible solution has exactly $k/m$ elements in each group; otherwise the remaining $k \bmod m$ places can be distributed among the groups in several ways. This simple fact matters for the local search (Section~\ref{sec:nbh}); in the benchmark it holds for 36 of the 80 synthetic instances and for all 15 Adult instances. In the experiments the elements are points in $\mathbb{R}^D$, with $D=2$ for the synthetic instances and $D=6$ for Adult, and $d_{ij}$ is the Euclidean distance.

With $m=1$ and $l_1=u_1=k$ the model is the MMDP, so FMMD is NP-hard \citep{Erkut1990,Ravi1994}. Model \eqref{eq:obj}--\eqref{eq:fair} can be linearized with binary variables for the elements, a variable for the objective value and a big-$M$ constraint for every pair \citep{Marti2022}, but this formulation has $O(n^2)$ constraints and a weak relaxation. The exact method FMMD-E of \citet{Wang2023b} instead solves a sequence of decision problems over distance thresholds, in the spirit of \citet{SayyadyFathi2016}: for a threshold $\ell$, an integer program looks for $k$ elements with pairwise distances at least $\ell$ that satisfy \eqref{eq:fair}. \citet{Zheng2026} report that it proves optimality for all synthetic instances with $n\le 1000$ and for none with $n=10{,}000$.

\subsection{Related work}

\citet{Moumoulidou2021} introduced the max--min diversity problem with a fixed number of elements per group and gave approximation algorithms for two and for more groups. \citet{Addanki2022} improved the approximation ratios and the running times. \citet{Wang2022} and \citet{Wang2023a} studied the streaming and sliding-window settings, and \citet{Kurkure2024} gave faster algorithms for points in $\mathbb{R}^d$. \citet{Wang2023b} proposed the exact method FMMD-E and the scalable approximation FMMD-S, which first builds a small set of candidates by farthest-first traversal and then solves an integer program for a fair independent set on these candidates, decreasing the distance threshold until a feasible set is found. FMMD-S is the approximation algorithm we use for comparison on the large instances.

\citet{Zheng2026} were the first to treat FMMD with metaheuristics. Their PTS1 starts from a greedy solution and improves it with swaps chosen by a probabilistic rule, guided by a tabu list and a frequency memory. PTS2 moves the memory into the construction phase, and Advanced-PTS adds strategic oscillation between feasible and infeasible solutions and a perturbation based on elite solutions. On their benchmark Advanced-PTS is the best method and PTS1 the best of the basic variants. Both codes are public, and both store three $n\times n$ matrices. Table~\ref{tab:lit} summarizes the approaches.

\begin{table}[!htb]
\centering
\caption{Solution approaches for the fair max--min diversity problem.}\label{tab:lit}
\footnotesize
\begin{tabular}{@{}>{\raggedright\arraybackslash}p{3.9cm}>{\raggedright\arraybackslash}p{5.9cm}>{\raggedright\arraybackslash}p{2.7cm}@{}}
\toprule
Reference & Methods & Type \\
\midrule
\citet{Moumoulidou2021} & algorithms for two and for $m$ groups & approximation \\
\citet{Addanki2022} & improved ratios, scalable variants & approximation \\
\citet{Wang2022,Wang2023a} & streaming and sliding-window algorithms & approximation \\
\citet{Wang2023b} & FMMD-E (thresholds + ILP), FMMD-S (candidate set + ILP) & exact, approximation \\
\citet{Kurkure2024} & faster algorithms in $\mathbb{R}^d$ & approximation \\
\citet{Zheng2026} & GRASP, PTS1, PTS2, Advanced-PTS & metaheuristic \\
This paper & GVNS with linear memory & metaheuristic \\
\bottomrule
\end{tabular}
\end{table}

VNS changes the neighborhood in a systematic way, both in the descent towards a local optimum and in the perturbation used to leave it \citep{Mladenovic1997,Hansen2019}. It rests on three observations: a local optimum with respect to one neighborhood structure is not necessarily a local optimum with respect to another; a global optimum is a local optimum with respect to all neighborhood structures; and for many problems local optima with respect to one or several neighborhoods are relatively close to each other. The basic scheme can be adapted with small changes, which has led to many variants such as variable neighborhood descent (VND), reduced, skewed and general VNS, and variable neighborhood decomposition search \citep{Hansen2017}, most of them with only a few parameters. In general VNS (GVNS) the local search is itself a VND over several neighborhoods.

On diversity problems a simple VNS often beats more complex methods. A basic VNS was successful on the minimum differential dispersion problem \citep{Mladenovic2016} and on the max-mean diversity problem \citep{Brimberg2017}, a point discussed in a wider context by \citet{Brimberg2023}; an overview of VNS for diversity and dispersion problems is given by \citet{Urosevic2023}. Basic, general and skewed VNS were compared on the capacitated dispersion problem by \citet{Mladenovic2022}. For the max--min diversity problem with capacity and budget constraints, \citet{LozanoOsorio2022} used a multi-start basic VNS, and \citet{Radanovic2025} obtained better results with a GVNS over three swap neighborhoods. FMMD differs from these problems in the type of side constraint: the bounds count elements per group, so the feasibility of a swap depends only on the groups of the two elements involved. This makes two neighborhoods natural, and it also makes the search behave differently depending on whether $m$ divides $k$.

\subsection{An example}

\begin{figure}[!htb]
\centering
\includegraphics[width=\textwidth]{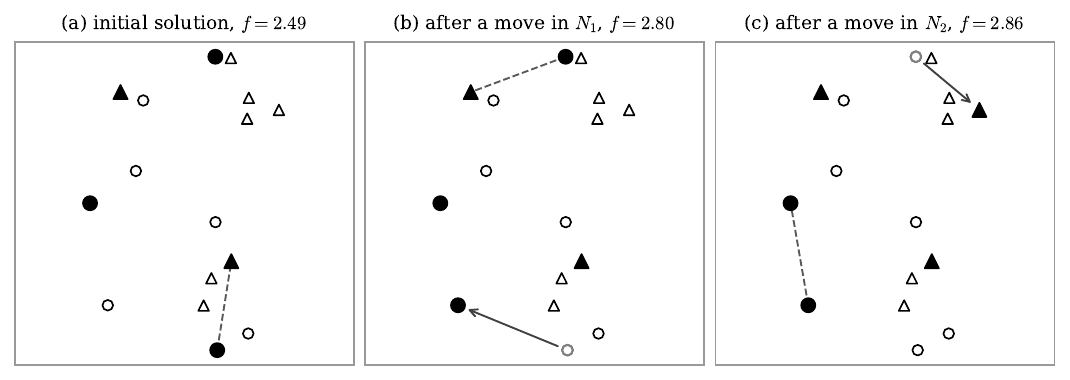}
\caption{A small FMMD instance with two groups (circles and triangles) and $k = 5$. Selected elements are filled, an arrow leads from the element removed by the last move to the element added, and the dashed segment joins the closest pair of selected elements. (a)~Initial solution of the farthest-first construction. (b)~Solution after a swap within a group. (c)~Solution after a swap between groups.}\label{fig:example}
\end{figure}

Figure~\ref{fig:example}(a) shows a small instance with $n=16$ points in the plane, two groups (circles and triangles) and $k=5$, so $l_c=2$ and $u_c=3$ for both groups. Selected points are filled, and the dashed segment joins the closest pair of selected points. Its length is the diversity $f(S)=2.49$, and its two end points are the only elements whose removal can increase it. Panels (b) and (c) show two moves of the local search of Section~\ref{sec:gvns}: a swap inside the group of circles, and a swap that replaces a circle with a triangle, which is allowed because the solution in (b) has three circles and two triangles.

\section{General variable neighborhood search for FMMD}\label{sec:gvns}

A VNS heuristic repeats three steps until a stopping criterion is met: shaking, which moves the current solution to a random point of a neighborhood of a given size; local search; and the neighborhood change step, which decides whether the new local optimum is accepted and which shaking size is used next. In our GVNS the local search is a VND over two neighborhoods and the stopping criterion is a CPU time limit. We describe the components in the order in which they depend on each other: the data kept for a solution (Section~\ref{sec:data}), the order used to compare solutions (Section~\ref{sec:lex}), the initial solution (Section~\ref{sec:init}), the neighborhoods and the evaluation of moves (Section~\ref{sec:nbh}), the VND (Section~\ref{sec:vnd}), the shaking (Section~\ref{sec:shake}) and the main loop (Section~\ref{sec:main}).

\subsection{Solution representation and auxiliary data}\label{sec:data}

A solution is stored as the list $S$ of its $k$ elements, a 0/1 array that marks the selected elements, and the counts $q_c=|S\cap V_c|$ of selected elements in every group. For every element $i\in V$, selected or not, we keep the distance $d^1_i$ to the nearest selected element other than $i$, the distance $d^2_i$ to the second nearest one, and the elements $w^1_i$ and $w^2_i$ at which these distances are attained. The diversity of $S$ is then $f(S)=\min_{s\in S} d^1_s$, and we call
\[
C(S)=\{\,s\in S : d^1_s=f(S)\,\}
\]
the set of critical elements of $S$. These are the elements of $S$ that belong to a closest pair.

The arrays $d^1,d^2,w^1,w^2$ are built from scratch in $O(nk)$ time. After a swap that removes $u$ and adds $v$, they are updated in a single pass over $V$. For an element $i$ with $w^1_i\neq u$ and $w^2_i\neq u$ it is enough to compare $d_{iv}$ with $d^1_i$ and $d^2_i$; for the other elements the two nearest selected elements are recomputed in $O(k)$. Every selected element is the nearest or second nearest selected element of about $2n/k$ points on average, so an update costs $O(n)$ in practice.

Distances are never stored. They are computed from the attributes when needed, so the algorithm uses $O(nD)$ memory: the attributes and a few arrays of length $n$. For the Adult instances a full distance matrix in double precision would take 17.8\,GB, while the attributes take 2.3\,MB.

\subsection{Comparing solutions}\label{sec:lex}

The max--min objective has large plateaus. Most swaps leave the closest pair untouched, so $f$ does not change whatever happens to the rest of the solution, and a local search that looks only at $f$ has no reason to prefer one of these neighbors to another. \citet{Zheng2026} break such ties by the number of critical elements. We use a finer order. For a solution $S$ let
\[
\phi(S)=\Big(\,\mathrm{sort}\big(d^1_s : s\in S\big),\; \textstyle\sum_{\{a,b\}\subseteq S} d_{ab}\Big),
\]
where the sorting is in nondecreasing order. Solutions are compared lexicographically by $\phi$, and we write $S'\lexgt S$ when $\phi(S')$ is lexicographically larger than $\phi(S)$. The first entry of the sorted vector is $f(S)$, so a solution with a larger diversity is always preferred and the objective of the problem does not change. If the diversities are equal, the solution with fewer critical elements wins, because every critical element contributes one entry equal to $f(S)$; this is the criterion of PTS1. If these are also equal, the next smallest nearest-neighbor distance decides, and so on. The sum of all pairwise distances is used only when the whole vectors coincide.

The last component needs care. In the Adult data many records coincide in the six attributes used to compute distances; adult\_m2, for instance, contains 461 groups of identical points. Swapping two identical points gives the same solution with a sum that differs only by rounding, and without a tolerance the VND accepted such swaps as improvements and cycled. We therefore accept an improvement of the sum only when it exceeds $10^{-9}(1+\Sigma(S))$, where $\Sigma(S)=\sum_{\{a,b\}\subseteq S} d_{ab}$ is the sum for the current solution; the sorted distance vectors are compared exactly.

\subsection{Initial solution}\label{sec:init}

The initial solution is built by the farthest-first rule \citep{Gonzalez1985,Ravi1994}, restricted to elements that keep the group bounds satisfiable (Algorithm~\ref{alg:init}). An element $v$ of group $c$ is admissible for a partial solution with $q$ elements when $q_c<u_c$ and, unless group $c$ is still below its lower bound, the places that remain after adding $v$ suffice to bring every group up to its lower bound. The first element is the admissible element of largest eccentricity $\max_{j} d_{vj}$, and every following element is the admissible element farthest from the elements already chosen. Since both end points of a longest pair have the largest eccentricity, ties occur already in Line~2; in this step and in Line~5 they are broken in favor of the element with the smallest index. The construction is deterministic, so it is computed once per instance and all runs start from the same solution; its CPU time is added to the time of every run. It takes $O(n^2)$ time for the eccentricities and $O(nk)$ for the rest. A random first element would give a different initial solution in every run; Section~\ref{sec:exp-abl} shows that this does not improve the results.

\begin{algorithm}[!htb]
\caption{Construction of the initial solution}\label{alg:init}
\begin{algorithmic}[1]
\Require instance $(V,d,V_1,\dots,V_m,l,u,k)$
\Ensure feasible solution $S$
\State $S\gets\emptyset$; \; $q_c\gets 0$ for $c=1,\dots,m$
\State $v\gets \arg\max\{\max_{j\in V} d_{vj} : v \text{ admissible}\}$
\State $S\gets\{v\}$; \; increase $q_{g(v)}$
\While{$|S|<k$}
  \State $v\gets \arg\max\{\min_{s\in S} d_{vs} : v\notin S,\ v \text{ admissible}\}$
  \State $S\gets S\cup\{v\}$; \; increase $q_{g(v)}$
\EndWhile
\State \Return $S$
\end{algorithmic}
\end{algorithm}

Here $g(v)$ denotes the group of element $v$. In Figure~\ref{fig:example}(a) the solution produced by Algorithm~\ref{alg:init} has diversity 2.49.

\subsection{Neighborhoods and move evaluation}\label{sec:nbh}

Both neighborhoods consist of swaps that remove one element $u\in S$ and add one element $v\notin S$:
\begin{itemize}
\item $\Nb(S)$: $v$ belongs to the same group as $u$. The counts $q_c$ do not change, so every such swap is feasible.
\item $\Nc(S)$: $v$ belongs to another group. The swap is feasible when $q_{g(u)}-1\ge l_{g(u)}$ and $q_{g(v)}+1\le u_{g(v)}$.
\end{itemize}
When $m$ divides $k$ the bounds coincide and $\Nc(S)$ is empty, so on these instances the search moves only through $\Nb$ and the group sizes stay those of the initial solution.

In both neighborhoods only critical elements are considered for removal. If $u\notin C(S)$, at least one closest pair of $S$ survives the swap, so the diversity cannot increase; and if it stays the same, the critical elements of $S$ remain critical, so their number cannot decrease either. The neighborhoods therefore contain about $|C(S)|\,n/m$ and at most $|C(S)|\,n$ swaps, and $|C(S)|$ is usually two or only slightly larger.

To evaluate the swaps that remove a given $u$, we first compute for every $s\in S\setminus\{u\}$ its nearest-neighbor distance without $u$, which is $d^1_s$ if $w^1_s\neq u$ and $d^2_s$ otherwise. For a candidate $v$ the new nearest-neighbor distance of $s$ is the minimum of this value and $d_{sv}$, and the nearest-neighbor distance of $v$ itself is $d^1_v$ or $d^2_v$, again depending on whether $w^1_v=u$. A candidate is rejected as soon as one of these distances falls below a threshold, which is $f(S)$ before an acceptable candidate has been found and afterwards the larger of $f(S)$ and the smallest nearest-neighbor distance of the best candidate so far. Most candidates are rejected after a few distance computations. A candidate that survives costs $O(k)$ distance computations and a sort of $k$ numbers.

Figure~\ref{fig:example} shows one move from each neighborhood. In (b) the critical circle at the bottom of panel (a) is replaced by another circle and the diversity grows from 2.49 to 2.80. No swap in $\Nb$ improves this solution further, but the swap in (c), which replaces a critical circle with a triangle, gives 2.86.

\subsection{Variable neighborhood descent}\label{sec:vnd}

The VND (Algorithm~\ref{alg:vnd}) uses best improvement and the order $\Nb,\Nc$. It applies the best improving swap of $\Nb$ as long as one exists. When $\Nb$ has no improving swap, it applies the best improving swap of $\Nc$, if there is one, and returns to $\Nb$. It stops when neither neighborhood contains an improving swap. The within-group neighborhood comes first because it is smaller by a factor of about $m$ and because it is the only one available when $m$ divides $k$. Best improvement is affordable here because only critical elements are removed and most candidate swaps are rejected after a few distance computations (Section~\ref{sec:nbh}). In Section~\ref{sec:exp-abl} we compare it with first improvement, which turns out to be clearly worse.

\begin{algorithm}[!htb]
\caption{VND$(S)$}\label{alg:vnd}
\begin{algorithmic}[1]
\Loop
  \While{some $S'\in\Nb(S)$ satisfies $S'\lexgt S$}
    \State $S\gets$ the best solution of $\Nb(S)$ with respect to $\phi$
  \EndWhile
  \If{some $S'\in\Nc(S)$ satisfies $S'\lexgt S$}
    \State $S\gets$ the best solution of $\Nc(S)$ with respect to $\phi$
  \Else
    \State \Return $S$
  \EndIf
\EndLoop
\end{algorithmic}
\end{algorithm}

\subsection{Shaking}\label{sec:shake}

Shaking of size $j$ performs $j$ random swaps of the $\Nb$ type (Algorithm~\ref{alg:shake}). For each swap, the element to remove is chosen with probability $\beta$ among the critical elements of the solution being shaken that are still selected, and otherwise uniformly from $S$. The element to add is chosen uniformly among the unselected elements of the same group. Shaking therefore never changes the group sizes; this is left to the VND through $\Nc$. The bias towards critical elements makes small shakes useful, because removing a critical element is the only kind of move that can raise the diversity directly.

\begin{algorithm}[!htb]
\caption{Shake$(S,j,\beta)$}\label{alg:shake}
\begin{algorithmic}[1]
\State $R\gets C(S)$
\For{$t=1,\dots,j$}
  \If{$R\cap S\neq\emptyset$ and $\mathrm{rand}()<\beta$}
    \State choose $u$ uniformly from $R\cap S$
  \Else
    \State choose $u$ uniformly from $S$
  \EndIf
  \State choose $v$ uniformly from $V_{g(u)}\setminus S$
  \State $S\gets (S\setminus\{u\})\cup\{v\}$; \; $R\gets R\setminus\{u\}$
\EndFor
\State \Return $S$
\end{algorithmic}
\end{algorithm}

\subsection{Main loop with adaptive shaking and restarts}\label{sec:main}

The main loop (Algorithm~\ref{alg:gvns}) keeps a working solution $S$, from which it shakes, separately from the best solution $S^*$ of the run. The basic cycle shakes $S$ with sizes $j=1,\dots,j_{\mathrm{cap}}$ and applies the VND after each shake. If the result is better than $S$ with respect to $\phi$, it becomes the new working solution, $j$ is reset to 1, $j_{\mathrm{cap}}$ is reset to $j_{\max}=\max\{4,\operatorname{round}(0.2k)\}$, and $S^*$ is updated if necessary; otherwise $j$ is increased. Two mechanisms act only when the search stops improving.
\begin{enumerate}
\item[(A)] \emph{Adaptive shaking.} When a whole cycle $j=1,\dots,j_{\mathrm{cap}}$ ends without improvement, $j_{\mathrm{cap}}$ grows by $j_{\mathrm{step}}=\max\{1,\operatorname{round}(0.1k)\}$, up to $j_{\mathrm{big}}=\max\{j_{\max},\operatorname{round}(0.5k)\}$. Each cycle still starts with $j=1$, so small shakes are not abandoned.
\item[(B)] \emph{Restart from the best solution.} If $j_{\mathrm{cap}}$ has reached $j_{\mathrm{big}}$ and the working solution has not improved for $\tau T_{\max}$ seconds, where $T_{\max}$ is the time limit, the working solution is replaced by a copy of $S^*$ in which $r=\max\{1,\operatorname{round}(0.5k)\}$ random elements are swapped with random elements of their groups ($\beta=0$), and the VND is applied.
\end{enumerate}
As long as the search keeps improving, the algorithm behaves as the standard GVNS. The two mechanisms change only what a run does after it has stalled, and $S^*$ is never lost. Their separate effect is measured in Section~\ref{sec:exp-abl}.

\begin{algorithm}[!htb]
\caption{GVNS with adaptive shaking and restarts}\label{alg:gvns}
\begin{algorithmic}[1]
\Require instance, time limit $T_{\max}$, parameters $\beta,\tau,j_{\max},j_{\mathrm{step}},j_{\mathrm{big}},r$
\Ensure best solution found $S^*$
\State $S\gets$ VND(initial solution of Algorithm~\ref{alg:init}); \; $S^*\gets S$
\State $j_{\mathrm{cap}}\gets j_{\max}$; \; $t_{\mathrm{last}}\gets$ time()
\While{time() $<T_{\max}$}
  \State $j\gets 1$
  \While{$j\le j_{\mathrm{cap}}$ \textbf{and} time() $<T_{\max}$}
    \State $S'\gets$ VND(Shake$(S,j,\beta)$)
    \If{$S'\lexgt S$}
      \State $S\gets S'$; \; $j\gets 1$; \; $j_{\mathrm{cap}}\gets j_{\max}$; \; $t_{\mathrm{last}}\gets$ time()
      \State \textbf{if} $S\lexgt S^*$ \textbf{then} $S^*\gets S$
    \Else
      \State $j\gets j+1$
    \EndIf
  \EndWhile
  \If{$j_{\mathrm{cap}}<j_{\mathrm{big}}$}
    \State $j_{\mathrm{cap}}\gets\min\{j_{\mathrm{big}},\,j_{\mathrm{cap}}+j_{\mathrm{step}}\}$ \Comment{(A)}
  \ElsIf{time() $-\,t_{\mathrm{last}}\ge\tau T_{\max}$}
    \State $S\gets$ VND(Shake$(S^*,r,0)$); \; $j_{\mathrm{cap}}\gets j_{\max}$; \; $t_{\mathrm{last}}\gets$ time() \Comment{(B)}
    \State \textbf{if} $S\lexgt S^*$ \textbf{then} $S^*\gets S$
  \EndIf
\EndWhile
\State \Return $S^*$
\end{algorithmic}
\end{algorithm}

The time to the best solution of a run is measured in the same way as in the public code of PTS1 \citep{Zheng2026}: it is the CPU time from the start of the run, including the construction, to the last update of $S^*$ that increased the diversity or kept it and reduced the number of critical elements.

\section{Computational experiments}\label{sec:exp}

The experiments answer five questions. How does GVNS compare with the tabu searches PTS1 and Advanced-PTS on the standard benchmark (Sections~\ref{sec:exp-pts}--\ref{sec:exp-bks})? How much memory do the methods need (Section~\ref{sec:exp-mem})? How good are the solutions on instances that the tabu searches cannot handle on ordinary hardware, the Adult instances (Section~\ref{sec:exp-adult}) and new instances with up to $10^5$ elements (Section~\ref{sec:exp-large})? And which components of GVNS are responsible for its behavior (Section~\ref{sec:exp-abl})?

\subsection{Instances}\label{sec:inst}

We use the 95 benchmark instances of \citet{Zheng2026}, available in their repository, and 40 new large instances (Table~\ref{tab:inst}). The 80 synthetic benchmark instances were generated by the procedure of \citet{Wang2023a}: points in the plane are sampled from ten Gaussian clusters with centers drawn from $[-10,10]^2$ and identity covariance, and are assigned to $m\in\{2,4,6,8\}$ groups uniformly at random. There are four sizes, $n\in\{100,500,1000,10{,}000\}$, and $k\in\{10,20,30,40,50\}$. The Adult instances come from the Adult data set \citep{Becker1996}, which contains 48{,}842 records from the 1994 US census. Each record, that is each person, is described by six numeric attributes standardized to zero mean and unit variance, and the groups are defined by sex ($m=2$), race ($m=5$) or both ($m=10$). With the same five values of $k$ this gives 15 instances; we write adult\_m$m$ for the instance with $m$ groups.

The new instances were generated in the same way as the synthetic benchmark, with $n = 50{,}000$ and $n = 100{,}000$, using the \texttt{make\_blobs} function of scikit-learn \citep{Pedregosa2011} with ten centers in $[-10,10]^2$, unit standard deviation and seed $n$. For each $n$ the same points are used for all $m\in\{2,4,6,8\}$, and the groups are assigned uniformly at random. With $k\in\{10,\dots,50\}$ this gives 40 instances, which are available in the same format as the benchmark.

\begin{table}[!htb]
\centering
\caption{Instances and time limits per run.}\label{tab:inst}
\small
\begin{tabular}{lrcccrr}
\toprule
Set & $n$ & $D$ & $m$ & $k$ & Instances & $T_{\max}$ (s) \\
\midrule
Synthetic & 100 & 2 & 2, 4, 6, 8 & 10, 20, \dots, 50 & 20 & 30 \\
Synthetic & 500 & 2 & 2, 4, 6, 8 & 10, 20, \dots, 50 & 20 & 30 \\
Synthetic & 1000 & 2 & 2, 4, 6, 8 & 10, 20, \dots, 50 & 20 & 60 \\
Synthetic & 10{,}000 & 2 & 2, 4, 6, 8 & 10, 20, \dots, 50 & 20 & 60 \\
Adult & 48{,}842 & 6 & 2, 5, 10 & 10, 20, \dots, 50 & 15 & 600 \\
Large (new) & 50{,}000 & 2 & 2, 4, 6, 8 & 10, 20, \dots, 50 & 20 & 600 \\
Large (new) & 100{,}000 & 2 & 2, 4, 6, 8 & 10, 20, \dots, 50 & 20 & 600 \\
\bottomrule
\end{tabular}
\end{table}

\subsection{Experimental setup}\label{sec:setup}

GVNS is written in C++ and compiled with the GNU compiler and option \texttt{-O3} (with \texttt{-march=native} for the instances with $n\ge 50{,}000$). GVNS was run on a laptop with an AMD Ryzen 7 7730U processor (8 cores, base clock 2.0\,GHz) and 16\,GB of memory under 64-bit Windows. Independent runs were executed in parallel with OpenMP, eight at a time; time is the CPU time of the thread that executes the run, and on Windows its resolution is about 15.6\,ms. The time limits are those of \citet{Zheng2026} (Table~\ref{tab:inst}), and we use 600\,s also for the new large instances. Each instance was solved in 24 independent runs, run $r$ with seed $r$. Since the construction is deterministic, all randomness comes from the shaking and the restarts. For each instance we report the best, average and worst diversity over the runs, the average time $t$ to the best solution as defined at the end of Section~\ref{sec:main}, and \#succ, the number of runs that reached the best value.

The reference methods were run as follows.
\begin{itemize}
\item \emph{PTS1}: results obtained with the public code of \citet{Zheng2026}, ten runs per instance with the same time limits.
\item \emph{Advanced-PTS}: the per-instance results that \citet{Zheng2026} published in their public repository (file \texttt{result.xlsx}), that is, the best, average and worst value over ten runs and the average time to the best solution for each of the 95 benchmark instances. They were obtained on a server with an Intel Xeon Gold 6226R processor with the time limits of Table~\ref{tab:inst}, and the values are given with six significant digits. As a check, we also ran the public code of Advanced-PTS on our laptop for the 80 synthetic instances, without changing the algorithm or its parameters. On the 60 instances with $n\le 1000$ the best values coincide with the published ones on every instance, and in each size class the comparison with GVNS leads to the same conclusions as the comparison with the published values reported below. We use the published values because they also cover the Adult instances, which the code cannot solve on a laptop (Section~\ref{sec:exp-mem}).
\item \emph{FMMD-S}: the original implementation of \citet{Wang2023b}, as published in the repository of \citet{Kurkure2024}, run without changes with $\varepsilon=0.05$, Gurobi 14.0 as the integer programming solver \citep{Gurobi2025} and a limit of 300\,s per integer program. The algorithm is deterministic, so it was run once per instance, on a Linux server. On the 80 synthetic instances its mean deviations from the best known values are 9.77\%, 13.77\%, 15.41\% and 17.30\% for $n=100$, 500, 1000 and 10{,}000, close to the 9.74\%, 13.67\%, 15.53\% and 17.11\% reported by \citet{Zheng2026}.
\item \emph{Greedy}: the fair farthest-first algorithm, which starts from the first element and repeatedly adds the element farthest from the selected ones among the groups that may still receive an element. It is the simplest method with linear memory and serves as a baseline on the large instances.
\end{itemize}

Two methods are compared on a set of instances by the Wilcoxon signed-rank test \citep{Wilcoxon1945,Derrac2011}, applied separately to the best, average and worst values. Differences below the precision with which the values are recorded are treated as ties and left out of the test: $6\cdot10^{-6}$ in general and $1.5\cdot10^{-5}$ in comparisons with Advanced-PTS, whose output has six significant digits. The $p$-values are two-sided and adjusted by the Holm procedure \citep{Holm1979} over the three tests made for each pair of methods. In the ablation study the six variants are first compared by the Friedman test \citep{Friedman1937}. Relative differences are given in percent, $100\,(f_{\mathrm{GVNS}}-f_{\mathrm{ref}})/f_{\mathrm{ref}}$, so a positive value means that GVNS is better, and deviations from the best known value (BKS) are $100\,(f_{\mathrm{BKS}}-f)/f_{\mathrm{BKS}}$, where BKS is the largest value found by PTS1, Advanced-PTS or GVNS in Sections~\ref{sec:exp-pts}--\ref{sec:exp-bks}, or reported by \citet{Zheng2026}; in the ablation study (Section~\ref{sec:exp-abl}) the values found by all variants are also taken into account. A value of GVNS that exceeds all of them is called a new best known value.

The numbers of runs differ: 24 for GVNS and ten for PTS1 and Advanced-PTS. The expected average over the runs does not depend on their number, so averages can be compared directly. The best of 24 runs, however, tends to be higher than the best of ten runs of the same method, and the worst of 24 runs tends to be lower. This favors GVNS in best values and works against it in worst values, and it should be kept in mind when reading Sections~\ref{sec:exp-pts} and~\ref{sec:exp-adv}. The times of Advanced-PTS were measured on a different machine and are only indicative.

\subsection{Parameter settings}\label{sec:params}

Table~\ref{tab:params} lists the parameters and the values used in all experiments. The values of $\beta$ and $j_{\max}$ were fixed during the development of the basic GVNS on the synthetic instances. For the two mechanisms of Section~\ref{sec:main} we ran a short screening on eight instances with $n=500$, ten runs of 15\,s each, and compared three versions with the basic GVNS: adaptive shaking alone, adaptive shaking with restarts from the perturbed best solution, and adaptive shaking with restarts from a new randomized farthest-first solution, in which one of the three farthest admissible elements is chosen at random in every step. The second version improved the average value on seven of the eight instances and was worse on none (Wilcoxon $p=0.016$); restarts from randomized solutions gave similar averages but slightly weaker best and worst values. We kept the second version. The values were not tuned further, and an automatic configuration, for example with irace \citep{LopezIbanez2016}, might improve the results.

\begin{table}[!htb]
\centering
\caption{Parameters of GVNS.}\label{tab:params}
\footnotesize
\begin{tabular}{@{}lp{6.8cm}l@{}}
\toprule
Parameter & Meaning & Value \\
\midrule
$\beta$ & probability of removing a critical element in shaking & 0.3 \\
$j_{\max}$ & initial upper limit of the shaking size & $\max\{4,\operatorname{round}(0.2k)\}$ \\
$j_{\mathrm{step}}$ & increase of the shaking limit, mechanism (A) & $\max\{1,\operatorname{round}(0.1k)\}$ \\
$j_{\mathrm{big}}$ & largest shaking size, mechanism (A) & $\max\{j_{\max},\operatorname{round}(0.5k)\}$ \\
$\tau$ & time without improvement before a restart, mechanism (B), as a fraction of $T_{\max}$ & 0.05 \\
$r$ & number of random swaps at a restart, mechanism (B) & $\max\{1,\operatorname{round}(0.5k)\}$ \\
\bottomrule
\end{tabular}
\end{table}

\subsection{Comparison with PTS1}\label{sec:exp-pts}

\begin{figure}[!htb]
\centering
\includegraphics[width=\textwidth]{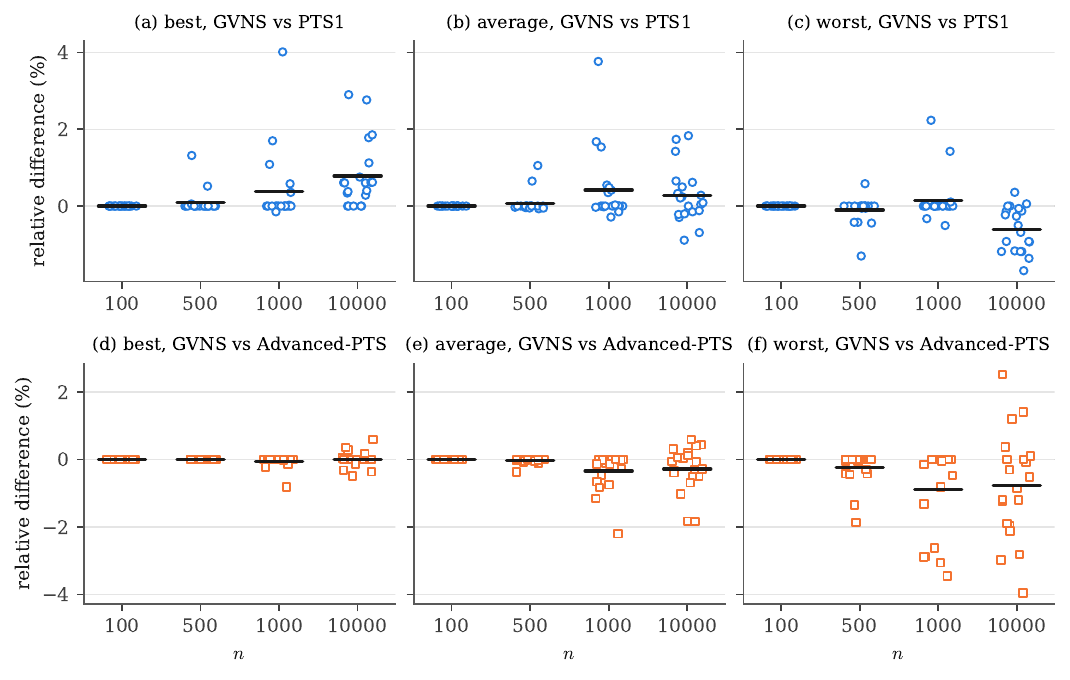}
\caption{Relative difference (\%) between GVNS and PTS1 (top) and between GVNS and the published results of Advanced-PTS (bottom) in best, average and worst value for each of the 80 synthetic instances, grouped by $n$. Positive values mean that GVNS is better; the horizontal bars are group means.}\label{fig:gaps}
\end{figure}

Table~\ref{tab:pts1} compares GVNS with PTS1 on the 80 synthetic instances, and the upper row of Figure~\ref{fig:gaps} shows the relative differences instance by instance.

\begin{table}[!htb]
\centering
\caption{GVNS compared with PTS1 on the 80 synthetic instances. $+/=/-$: number of instances on which GVNS is better, equal or worse; $\Delta$: mean relative difference in percent; $t$: average time to the best solution in seconds. GVNS: 24 runs, PTS1: ten runs per instance. The $p$-values refer to all 80 instances.}\label{tab:pts1}
\small
\setlength{\tabcolsep}{4pt}
\begin{tabular}{lcrcrcrrr}
\toprule
 & \multicolumn{2}{c}{Best} & \multicolumn{2}{c}{Average} & \multicolumn{2}{c}{Worst} & \multicolumn{2}{c}{$t$ (s)} \\
\cmidrule(lr){2-3}\cmidrule(lr){4-5}\cmidrule(lr){6-7}\cmidrule(lr){8-9}
$n$ & $+/=/-$ & $\Delta$ & $+/=/-$ & $\Delta$ & $+/=/-$ & $\Delta$ & PTS1 & GVNS \\
\midrule
100 & 0/20/0 & 0.00 & 0/20/0 & 0.00 & 0/20/0 & 0.00 & 0.13 & 0.14 \\
500 & 3/17/0 & $+$0.09 & 2/12/6 & $+$0.07 & 1/13/6 & $-$0.11 & 2.73 & 3.16 \\
1000 & 6/13/1 & $+$0.38 & 9/6/5 & $+$0.42 & 4/13/3 & $+$0.15 & 6.11 & 12.39 \\
10{,}000 & 15/5/0 & $+$0.78 & 12/1/7 & $+$0.27 & 2/2/16 & $-$0.61 & 27.93 & 26.88 \\
\midrule
All & 24/55/1 & $+$0.31 & 23/39/18 & $+$0.19 & 7/48/25 & $-$0.14 & 9.22 & 10.64 \\
$p$ (Holm) & \multicolumn{2}{c}{$<$0.001} & \multicolumn{2}{c}{0.027} & \multicolumn{2}{c}{0.006} & & \\
\bottomrule
\end{tabular}
\end{table}

On the smallest instances the two methods cannot be told apart: for $n=100$ all 24 runs of GVNS end with the same value on every instance, equal to the best value of PTS1. For $n=500$ the solution quality is practically the same; GVNS finds a better best value on three instances and no worse one, and the differences in average and worst values are small, with a slight advantage for PTS1 in the number of instances. On the larger instances GVNS has a clear advantage in best and average values. For $n = 1000$ and $ n = 10{,}000$ its best value is better on 21 of the 40 instances and worse on one (blobs\_n1000\_m8 with $k=30$, by 0.15\%), and its average value is better on 21 instances and worse on 12. The largest differences occur on blobs\_n1000\_m8 with $k=40$, where GVNS is better by 4.0\% in best, 3.8\% in average and 2.2\% in worst value. Over all 80 instances GVNS is significantly better in best ($p<0.001$) and average values ($p=0.027$), and PTS1 is significantly better in worst values ($p=0.006$). Most of the weaker worst values come from $n=10{,}000$, where PTS1 is better on 16 of the 20 instances.

The times to the best solution are similar for $n=100$, 500 and 10{,}000. For $n=1000$ GVNS needs about twice as long (12.4 against 6.1\,s), partly because the restarts produce improvements late in the run (Section~\ref{sec:exp-abl}).

\subsection{Comparison with Advanced-PTS}\label{sec:exp-adv}

Table~\ref{tab:adv} compares GVNS with Advanced-PTS, the best method published so far, using the results that \citet{Zheng2026} report for each instance in their public repository. The comparison covers all 95 benchmark instances and is made separately for each size class and for the Adult instances. The lower row of Figure~\ref{fig:gaps} shows the relative differences on the synthetic instances.

\begin{table}[!htb]
\centering
\caption{GVNS compared with the published results of Advanced-PTS \citep{Zheng2026} on the 95 benchmark instances, by instance class (20 instances in each synthetic class, 15 Adult instances). $+/=/-$: number of instances on which GVNS is better, equal or worse; $\Delta$: mean relative difference in percent; $p$: Holm-adjusted $p$-value of the Wilcoxon signed-rank test within each row. A value of $p$ below 0.05 indicates a significant difference. GVNS: 24 runs, Advanced-PTS: ten runs per instance.}\label{tab:adv}
\footnotesize
\setlength{\tabcolsep}{2.4pt}
\begin{tabular}{lcrrcrrcrr}
\toprule
 & \multicolumn{3}{c}{Best} & \multicolumn{3}{c}{Average} & \multicolumn{3}{c}{Worst} \\
\cmidrule(lr){2-4}\cmidrule(lr){5-7}\cmidrule(lr){8-10}
$n$ / set & $+/=/-$ & $\Delta$ & $p$ & $+/=/-$ & $\Delta$ & $p$ & $+/=/-$ & $\Delta$ & $p$ \\
\midrule
100 & 0/20/0 & 0.00 & 1.000 & 0/20/0 & 0.00 & 1.000 & 0/20/0 & 0.00 & 1.000 \\
500 & 0/20/0 & 0.00 & 1.000 & 0/12/8 & $-$0.04 & 0.023 & 0/12/8 & $-$0.25 & 0.023 \\
1000 & 0/16/4 & $-$0.06 & 0.125 & 0/6/14 & $-$0.34 & $<$0.001 & 0/8/12 & $-$0.89 & $<$0.001 \\
10{,}000 & 8/7/5 & $+$0.12 & 0.382 & 12/1/7 & $+$0.16 & 0.382 & 7/7/6 & $+$0.03 & 0.685 \\
Adult & 11/4/0 & $+$0.83 & $<$0.001 & 14/1/0 & $+$1.43 & $<$0.001 & 14/1/0 & $+$1.94 & $<$0.001 \\
\midrule
Synthetic & 8/63/9 & $+$0.01 & 0.706 & 12/39/29 & $-$0.05 & 0.706 & 7/47/26 & $-$0.28 & 0.033 \\
All & 19/67/9 & $+$0.14 & 0.002 & 26/40/29 & $+$0.18 & 0.053 & 21/48/26 & $+$0.07 & 0.452 \\
\bottomrule
\end{tabular}
\end{table}

The table shows a clear dependence on the size of the instances. On the smallest instances, $n=100$, both methods find the same value in every run. For $n=500$ and $n=1000$ Advanced-PTS is more stable. The best values are equal on 36 of these 40 instances, and the four differences, all at $n=1000$, are not significant, but Advanced-PTS is significantly better in average and worst values, by 0.34\% and 0.89\% at $n=1000$. From $n=1000$ on, the relative performance of GVNS improves with the size of the instance. For $n=10{,}000$ the two methods are statistically indistinguishable, and GVNS has more wins in all three values: 8 against 5 in best, 12 against 7 in average and 7 against 6 in worst value. On the Adult instances, which with 48{,}842 elements are the largest of the benchmark, GVNS is significantly better in all three values ($p<0.001$). Its best value is better on 11 of the 15 instances and equal on the other four, and its average and worst values are better on 14 instances and equal on one, by 0.83\%, 1.43\% and 1.94\% on average. These results are discussed in Section~\ref{sec:exp-adult}.

Over all 95 benchmark instances GVNS finds a better best value on 19 instances and a worse one on nine, a statistically significant difference ($p=0.002$, mean difference $+0.14\%$). In average values it is better on 26 instances and worse on 29 ($+0.18\%$, $p=0.053$), and in worst values better on 21 and worse on 26 ($+0.07\%$, $p=0.45$). On the 80 synthetic instances alone the best and average values do not differ significantly, and Advanced-PTS is better in worst values ($p=0.033$), which is the effect of the instances with $n=500$ and $n=1000$. As noted in Section~\ref{sec:setup}, the larger number of GVNS runs favors it in best values and works against it in worst values.

The 60 instances with $n\le 1000$ have optimal values proven by the exact method FMMD-E, which are also given in the repository of \citet{Zheng2026}. Advanced-PTS finds the optimum of all 60 instances, and GVNS of 56 instances in its best run and of 38 in its worst run. For $n=10{,}000$ FMMD-E proves no optimum and finds a feasible solution only on 12 of the 20 instances, all of them worse than the best value of GVNS, and on the Adult instances it returns no solution.

The times to the best solution, which for Advanced-PTS were measured on a different machine, follow the same pattern. Advanced-PTS reaches its best values faster on the small instances (0.47 against 3.16\,s for $n=500$ and 9.6 against 12.4\,s for $n=1000$), the two methods are similar for $n=10{,}000$ (29.6 and 26.9\,s), and on the Adult instances GVNS is faster on every instance, with 232 against 334\,s on average, although it ran on a laptop and Advanced-PTS on a server.

\subsection{Deviations from the best known values}\label{sec:exp-bks}

Table~\ref{tab:bks} summarizes the solution quality of all methods as the mean deviation from the best known value. On the synthetic instances GVNS is within 0.06\% of the best known values in its best runs, closer than Advanced-PTS (0.07\%) and much closer than PTS1 (0.37\%); in average values it lies between the two tabu searches, and in worst values it is behind both. On the Adult instances the deviations of GVNS are 0.00\%, 0.65\% and 1.56\% in best, average and worst value, against 0.82\%, 2.04\% and 3.43\% for Advanced-PTS, so that the average run of GVNS is closer to the best known values than the best run of Advanced-PTS. The approximation algorithm FMMD-S is 14\% below the best known values on the synthetic instances and 11\% on the Adult instances, and on the synthetic instances its gap grows with the size of the instance.

\begin{table}[!htb]
\centering
\caption{Mean deviation (\%) from the best known value on the 80 synthetic and the 15 Adult instances. Advanced-PTS: published results of \citet{Zheng2026}; for PTS1 no per-instance results on Adult are available.}\label{tab:bks}
\small
\setlength{\tabcolsep}{2.9pt}
\begin{tabular}{lrrrrrrrrrr}
\toprule
 & \multicolumn{3}{c}{PTS1} & \multicolumn{3}{c}{Advanced-PTS} & \multicolumn{3}{c}{GVNS} & FMMD-S \\
\cmidrule(lr){2-4}\cmidrule(lr){5-7}\cmidrule(lr){8-10}\cmidrule(lr){11-11}
$n$ & Best & Avg & Worst & Best & Avg & Worst & Best & Avg & Worst & \\
\midrule
100 & 0.000 & 0.000 & 0.000 & 0.000 & 0.000 & 0.000 & 0.000 & 0.000 & 0.000 & 9.77 \\
500 & 0.094 & 0.106 & 0.140 & 0.000 & 0.000 & 0.000 & 0.000 & 0.036 & 0.246 & 13.77 \\
1000 & 0.431 & 0.761 & 1.063 & 0.000 & 0.016 & 0.029 & 0.061 & 0.358 & 0.923 & 15.41 \\
10{,}000 & 0.944 & 1.513 & 2.187 & 0.292 & 1.416 & 2.813 & 0.177 & 1.254 & 2.783 & 17.30 \\
\midrule
Synthetic & 0.367 & 0.595 & 0.848 & 0.073 & 0.358 & 0.711 & 0.060 & 0.412 & 0.988 & 14.06 \\
Adult & --- & --- & --- & 0.820 & 2.044 & 3.427 & 0.000 & 0.650 & 1.564 & 11.47 \\
\bottomrule
\end{tabular}
\end{table}

GVNS improves the best known values of 13 benchmark instances, three synthetic instances with $n=10{,}000$ and ten of the 15 Adult instances (Table~\ref{tab:newbks}). The improvements reach 2.27\% on adult\_m2 with $k=50$ and exceed 1\% on six instances.

\begin{table}[!htb]
\centering
\caption{New best known values found by GVNS. Previous: the largest value reported by \citet{Zheng2026} or found by any other method in this paper, including our runs of the Advanced-PTS code; gain: relative improvement in percent.}\label{tab:newbks}
\small
\begin{tabular}{lrrrr}
\toprule
Instance & $k$ & Previous & GVNS & Gain (\%) \\
\midrule
blobs\_n10000\_m2 & 30 & 3.75130 & 3.76193 & $+$0.28 \\
blobs\_n10000\_m2 & 40 & 3.13867 & 3.15718 & $+$0.59 \\
blobs\_n10000\_m8 & 50 & 2.71567 & 2.72045 & $+$0.18 \\
adult\_m2 & 20 & 5.64221 & 5.67519 & $+$0.58 \\
adult\_m2 & 30 & 4.90289 & 4.92615 & $+$0.47 \\
adult\_m2 & 40 & 4.28873 & 4.32067 & $+$0.74 \\
adult\_m2 & 50 & 3.95746 & 4.04749 & $+$2.27 \\
adult\_m5 & 20 & 4.88662 & 4.97354 & $+$1.78 \\
adult\_m5 & 40 & 3.58204 & 3.65847 & $+$2.13 \\
adult\_m5 & 50 & 3.23609 & 3.26960 & $+$1.04 \\
adult\_m10 & 20 & 4.80343 & 4.84819 & $+$0.93 \\
adult\_m10 & 30 & 3.94291 & 4.00329 & $+$1.53 \\
adult\_m10 & 40 & 3.48460 & 3.49741 & $+$0.37 \\
\bottomrule
\end{tabular}
\end{table}

\subsection{Memory requirements}\label{sec:exp-mem}

\begin{figure}[!htb]
\centering
\includegraphics[width=0.72\textwidth]{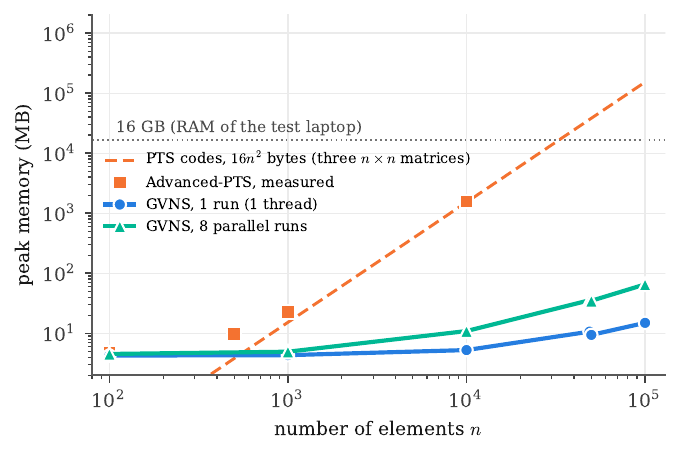}
\caption{Peak memory as a function of the number of elements (both axes logarithmic). The dotted line marks the memory of the laptop used in the experiments.}\label{fig:mem}
\end{figure}

Table~\ref{tab:mem} and Figure~\ref{fig:mem} report the peak memory, measured as the maximum resident set size of the process on Linux. For Advanced-PTS we measured a single task; for larger $n$ we give the size of its three $n\times n$ matrices, $16n^2$ bytes (8 bytes for a distance and 4 bytes for each entry of the tabu and frequency matrices), which agrees with the measured value for $n=10{,}000$. PTS1 stores the same three matrices. For GVNS we measured a single run and the eight parallel runs used in our experiments.

\begin{table}[!htb]
\centering
\caption{Peak memory of Advanced-PTS and GVNS. Measured values are maximum resident set sizes; the column $16n^2$ gives the size of the three $n\times n$ matrices of the PTS codes. 1\,MB $=2^{20}$ and 1\,GB $=2^{30}$ bytes.}\label{tab:mem}
\small
\begin{tabular}{rrrrrr}
\toprule
 & & \multicolumn{2}{c}{Advanced-PTS} & \multicolumn{2}{c}{GVNS} \\
\cmidrule(lr){3-4}\cmidrule(lr){5-6}
$n$ & $D$ & measured & $16n^2$ & 1 run & 8 parallel runs \\
\midrule
1000 & 2 & 22.9\,MB & 0.015\,GB & 4.3\,MB & 4.9\,MB \\
10{,}000 & 2 & 1.53\,GB & 1.49\,GB & 5.3\,MB & 10.9\,MB \\
48{,}842 & 6 & --- & 35.5\,GB & 10.7\,MB & 35.6\,MB \\
50{,}000 & 2 & --- & 37.3\,GB & 9.4\,MB & 34.8\,MB \\
100{,}000 & 2 & --- & 149.0\,GB & 15.0\,MB & 65.3\,MB \\
\bottomrule
\end{tabular}
\end{table}

The difference is large. With $n=10{,}000$ a single run of GVNS uses 5.3\,MB and Advanced-PTS 1.5\,GB, about 300 times more. With $n=48{,}842$ the PTS codes would need 35.5\,GB, more than twice the memory of our laptop, and we could not run them on the Adult instances (the results of Advanced-PTS on these instances in Section~\ref{sec:exp-adv} were obtained by its authors on a server); with $n=10^5$ they would need 149\,GB. GVNS solves these instances with 11 and 15\,MB per run, and with 36 and 65\,MB when eight runs are executed in parallel. Its memory is dominated by the attributes and by the auxiliary arrays of Section~\ref{sec:data}, and it grows linearly with $n$.

\subsection{Results on the Adult instances}\label{sec:exp-adult}

The Adult instances are the largest instances of the benchmark and the only ones with real data. The tabu search codes need 35.5\,GB of memory for them and cannot be run on ordinary hardware, but \citet{Zheng2026} solved them on a server and published the results of Advanced-PTS for each instance. Table~\ref{tab:adult} compares these results and FMMD-S with GVNS.

\begin{table}[!htb]
\centering
\caption{Results on the Adult instances ($n=48{,}842$, $T_{\max}=600$\,s). Advanced-PTS: published results of \citet{Zheng2026}, ten runs on a server; GVNS: 24 runs on a laptop. For each value the better of the two metaheuristics is in bold. $t$: average time to the best solution in seconds; \#succ: number of GVNS runs that reach its best value.}\label{tab:adult}
\small
\setlength{\tabcolsep}{3pt}
\resizebox{\textwidth}{!}{%
\begin{tabular}{rrrrrrrrrrrr}
\toprule
 & & FMMD-S & \multicolumn{3}{c}{Advanced-PTS} & \multicolumn{3}{c}{GVNS} & \multicolumn{2}{c}{$t$ (s)} & \\
\cmidrule(lr){3-3}\cmidrule(lr){4-6}\cmidrule(lr){7-9}\cmidrule(lr){10-11}
$m$ & $k$ & Value & Best & Avg & Worst & Best & Avg & Worst & Adv. & GVNS & \#succ \\
\midrule
2 & 10 & 7.02079 & 7.52310 & 7.39846 & 7.18635 & 7.52310 & \textbf{7.50237} & \textbf{7.49384} & 235 & 168 & 7 \\
2 & 20 & 5.08083 & 5.63265 & 5.58092 & 5.52591 & \textbf{5.67519} & \textbf{5.64571} & \textbf{5.62237} & 364 & 195 & 3 \\
2 & 30 & 4.38351 & 4.90289 & 4.78646 & 4.70756 & \textbf{4.92615} & \textbf{4.89911} & \textbf{4.87045} & 395 & 257 & 1 \\
2 & 40 & 3.70690 & 4.28873 & 4.26630 & 4.23261 & \textbf{4.32067} & \textbf{4.29826} & \textbf{4.26735} & 441 & 274 & 3 \\
2 & 50 & 3.44459 & 3.95746 & 3.91239 & 3.86371 & \textbf{4.04749} & \textbf{3.96428} & \textbf{3.90764} & 471 & 303 & 1 \\
\addlinespace
5 & 10 & 5.90678 & 6.52809 & 6.52809 & 6.52809 & 6.52809 & 6.52809 & 6.52809 & 125 & 11 & 24 \\
5 & 20 & 4.30767 & 4.88662 & 4.84638 & 4.76930 & \textbf{4.97354} & \textbf{4.92638} & \textbf{4.88662} & 366 & 276 & 5 \\
5 & 30 & 3.76306 & 4.16303 & 4.05283 & 3.99500 & \textbf{4.18224} & \textbf{4.17900} & \textbf{4.12361} & 322 & 222 & 22 \\
5 & 40 & 3.22811 & 3.58204 & 3.56194 & 3.54058 & \textbf{3.65847} & \textbf{3.60644} & \textbf{3.58204} & 362 & 341 & 2 \\
5 & 50 & 2.77030 & 3.23609 & 3.21241 & 3.17400 & \textbf{3.26960} & \textbf{3.24698} & \textbf{3.19529} & 312 & 285 & 3 \\
\addlinespace
10 & 10 & 5.88851 & 6.52809 & 6.44726 & 6.24383 & 6.52809 & \textbf{6.52809} & \textbf{6.52809} & 163 & 13 & 24 \\
10 & 20 & 4.09147 & 4.80343 & 4.72188 & 4.58000 & \textbf{4.84819} & \textbf{4.80502} & \textbf{4.74384} & 321 & 231 & 12 \\
10 & 30 & 3.67437 & 3.94291 & 3.88996 & 3.86628 & \textbf{4.00329} & \textbf{3.95080} & \textbf{3.87064} & 381 & 357 & 1 \\
10 & 40 & 3.16339 & 3.48460 & 3.42671 & 3.39117 & \textbf{3.49741} & \textbf{3.48801} & \textbf{3.42022} & 413 & 303 & 2 \\
10 & 50 & 2.77606 & 3.14267 & 3.10565 & 3.07356 & 3.14267 & \textbf{3.13569} & \textbf{3.10707} & 334 & 251 & 17 \\
\midrule
\multicolumn{2}{l}{Average, $m=2$} & 4.72732 & 5.26097 & 5.18891 & 5.10323 & \textbf{5.29852} & \textbf{5.26195} & \textbf{5.23233} & 381 & 239 & 3.0 \\
\multicolumn{2}{l}{Average, $m=5$} & 3.99518 & 4.47917 & 4.44033 & 4.40139 & \textbf{4.52239} & \textbf{4.49738} & \textbf{4.46313} & 297 & 227 & 11.2 \\
\multicolumn{2}{l}{Average, $m=10$} & 3.91876 & 4.38034 & 4.31829 & 4.23097 & \textbf{4.40393} & \textbf{4.38152} & \textbf{4.33397} & 322 & 231 & 11.2 \\
\addlinespace
\multicolumn{2}{l}{Average, all} & 4.21376 & 4.70683 & 4.64918 & 4.57853 & \textbf{4.74161} & \textbf{4.71362} & \textbf{4.67648} & 334 & 232 & 8.5 \\
\bottomrule
\end{tabular}}
\end{table}

GVNS is better than Advanced-PTS in best value on 11 of the 15 instances and equal on the other four, and better in average and worst value on 14 instances and equal on one; it is worse on no instance in any of the three values. The mean differences are 0.83\%, 1.43\% and 1.94\% in best, average and worst value, and all three are significant ($p<0.001$). The gains are largest on adult\_m2 with $k=50$ (2.27\% in best value) and adult\_m5 with $k=40$ (2.13\%). Even the worst of the 24 runs of GVNS is better than the average of the ten runs of Advanced-PTS on ten of the 15 instances. On ten instances GVNS improves the best known value. It also reaches its best solutions faster on every instance, in 232 against 334\,s on average, although it ran on a laptop and Advanced-PTS on a server.

Compared with FMMD-S, GVNS is better on all 15 instances, by 13.1\% on average in best value and by 11.3\% in worst value; even its worst run is at least 5.3\% better than FMMD-S on every instance. The deviation of FMMD-S from the best value of GVNS is 11.5\% on average, close to the 10.78\% that \citet{Zheng2026} report for FMMD-S with respect to their best known values. FMMD-S needed 31\,s on average and at most 73\,s with the original Python code.

The instances with $k=10$ and $m\in\{5,10\}$ appear to be easy for GVNS, since all its runs end with 6.52809. On the other instances the runs end with different values, and often only a few of them reach the best one (8.5 of 24 on average), which suggests that 600\,s is not much time for instances of this size; \citet{Zheng2026} report 2.13 successful runs out of ten for Advanced-PTS.

\subsection{Results on the large instances}\label{sec:exp-large}

Table~\ref{tab:large} summarizes the results on the 40 new instances with 50{,}000 and 100{,}000 elements; the values for each instance are given in Table~\ref{tab:app-large} in the appendix. Here too the tabu searches cannot be run, and we compare GVNS with FMMD-S and with the greedy algorithm.

\begin{table}[!htb]
\centering
\caption{GVNS compared with FMMD-S and the greedy algorithm on the 40 large instances. $+/=/-$ refers to the best value of GVNS; $\Delta$: mean relative difference in percent; min $\Delta$ worst: smallest relative difference of the worst GVNS run over the instances of the group; $p$: largest Holm-adjusted $p$-value of the three tests.}\label{tab:large}
\small
\setlength{\tabcolsep}{3.8pt}
\begin{tabular}{llcrrrrr}
\toprule
Reference & $n$ & $+/=/-$ & $\Delta$ best & $\Delta$ avg & $\Delta$ worst & min $\Delta$ worst & $p$ \\
\midrule
FMMD-S & 50{,}000 & 20/0/0 & $+$26.1 & $+$25.1 & $+$23.7 & $+$18.1 & $<$0.001 \\
 & 100{,}000 & 20/0/0 & $+$23.4 & $+$22.2 & $+$21.0 & $+$14.1 & $<$0.001 \\
 & All & 40/0/0 & $+$24.8 & $+$23.7 & $+$22.3 & $+$14.1 & $<$0.001 \\
\midrule
Greedy & 50{,}000 & 20/0/0 & $+$31.5 & $+$30.5 & $+$29.0 & $+$22.3 & $<$0.001 \\
 & 100{,}000 & 20/0/0 & $+$27.8 & $+$26.6 & $+$25.3 & $+$19.4 & $<$0.001 \\
 & All & 40/0/0 & $+$29.6 & $+$28.5 & $+$27.2 & $+$19.4 & $<$0.001 \\
\bottomrule
\end{tabular}
\end{table}

GVNS is better than FMMD-S on every instance, by 24.8\% in best and 22.3\% in worst value on average, and its worst run is at least 14.1\% better than FMMD-S. The advantage over the greedy algorithm is about 30\%. It is almost the same for all numbers of groups (between 24.1\% and 26.1\% in best value for $m=2,\dots,8$), so the fairness constraints do not make the problem harder for GVNS. It is smallest for $k=10$ (21.6\%) and between 23\% and 27\% for larger $k$.

The price is time. FMMD-S needs 12.5\,s on average for $n=50{,}000$ and 24.6\,s for $n=100{,}000$ with the original Python code, and the greedy algorithm less than a tenth of a second, while GVNS uses its whole time limit. Its last improvement comes on average after 246\,s for $n=50{,}000$ and after 301\,s for $n=100{,}000$, and the best value is reached by 5.9 and 2.7 of 24 runs. GVNS is therefore still improving late in the run, and a longer time limit would probably increase the difference further. A user who needs a solution within seconds should use FMMD-S; a user who can wait a few minutes obtains solutions that are about a quarter better.

\subsection{Ablation study}\label{sec:exp-abl}

To see which of the two mechanisms of Section~\ref{sec:main} is responsible for the behavior of GVNS, we ran four variants on the 40 synthetic instances with $n = 1000$ and $n = 10{,}000$, where the differences between methods are largest: the full GVNS, GVNS without restarts (mechanism A only), GVNS without adaptive shaking (mechanism B only, with the shaking limit fixed at $j_{\max}$), and the basic GVNS without both. We also tested two design choices of Section~\ref{sec:gvns} within the full GVNS: a random first element in Line~2 of Algorithm~\ref{alg:init}, drawn anew in every run, and first improvement in the VND, in which the critical elements and the candidates are examined in random order and the first improving swap is applied at once. All variants were run with the same code, 24 runs per instance, the same seeds, machine and time limits. Table~\ref{tab:abl} gives the results.

\begin{table}[!htb]
\centering
\caption{Ablation study and design choices on the 40 synthetic instances with $n = 1000$ and $n = 10{,}000$ (24 runs per instance). Upper part: variants of the two mechanisms of Section~\ref{sec:main}; lower part: the full GVNS with a random first element in the construction and with first improvement in the VND. Deviations from the best known value in percent, where the values found by all six variants are also taken into account; rank: mean Friedman rank of the average value among the six variants (1 is best); \#succ: mean number of runs reaching the best value; $t$: mean time to the best solution in seconds. The last three columns compare the full GVNS with each variant ($+/=/-$: full GVNS better, equal, worse; Holm-adjusted $p$ in parentheses).}\label{tab:abl}
\small
\setlength{\tabcolsep}{3.5pt}
\resizebox{\textwidth}{!}{%
\begin{tabular}{lrrrrrrccc}
\toprule
 & \multicolumn{3}{c}{Deviation (\%)} & & & & \multicolumn{3}{c}{Full GVNS vs variant} \\
\cmidrule(lr){2-4}\cmidrule(lr){8-10}
Variant & Best & Avg & Worst & Rank & \#succ & $t$ & Best & Avg & Worst \\
\midrule
Full GVNS (A+B) & 0.121 & 0.808 & 1.855 & 2.19 & 9.1 & 19.6 & \multicolumn{3}{c}{---} \\
Without restarts (A only) & 0.142 & 1.202 & 2.718 & 4.43 & 7.0 & 12.9 & 8/27/5\,(0.497) & 35/5/0\,($<$0.001) & 24/14/2\,($<$0.001) \\
Without adaptive shaking (B only) & 0.102 & 0.747 & 1.968 & 2.15 & 8.8 & 18.4 & 3/30/7\,(0.953) & 14/9/17\,(0.953) & 9/20/11\,(0.953) \\
Basic GVNS (neither) & 0.138 & 1.280 & 3.059 & 4.74 & 7.8 & 11.0 & 9/27/4\,(0.542) & 33/5/2\,($<$0.001) & 26/14/0\,($<$0.001) \\
\midrule
Random first element & 0.204 & 0.899 & 2.044 & 2.76 & 10.3 & 19.9 & 8/28/4\,(0.353) & 21/10/9\,(0.149) & 12/22/6\,(0.353) \\
First improvement & 1.156 & 2.041 & 3.012 & 4.74 & 8.3 & 22.5 & 24/15/1\,($<$0.001) & 32/6/2\,($<$0.001) & 26/14/0\,($<$0.001) \\
\bottomrule
\end{tabular}}
\end{table}

The Friedman test over the six variants finds significant differences in best ($\chi^2_5=53.1$), average ($\chi^2_5=106.3$) and worst values ($\chi^2_5=86.5$), all with $p<0.001$. The difference in best values is due to first improvement; among the four variants of the upper part it is not significant ($\chi^2_3=3.48$, $p=0.32$), while the differences in average and worst values are ($\chi^2_3=77.3$ and $57.6$, $p<0.001$). The pairwise comparisons show where the differences come from. Removing the restarts makes the average value worse on 35 instances and better on none, by 0.40\% on average, and the worst value worse on 24 instances and better on two, by 0.90\%. The basic GVNS loses about the same, 0.48\% in average and 1.26\% in worst value. Removing the adaptive shaking, on the other hand, changes nothing measurable: the full GVNS is better on 14 instances in average value and worse on 17, and none of the three differences is significant ($p=0.95$). The variant with restarts only even has a slightly better mean rank in average values (2.15 against 2.19).

The restart is therefore the component that makes GVNS robust, and the adaptive shaking is neutral on these instances. When a run stalls, increasing the strength of the shake around the working solution does not help; what helps is to return to the best solution of the run and to perturb about half of it. None of the mechanisms changes the best values, which are determined by the local search. We keep the adaptive shaking in the final configuration because it does not hurt and because all results of Sections~\ref{sec:exp-pts}--\ref{sec:exp-large} were obtained with it, but the simpler variant without it is equally effective. Both mechanisms increase the time to the best solution, from 11.0\,s for the basic GVNS to 19.6\,s for the full one, which is expected: they act only after the search has stalled, so the improvements they bring come late in the run. 

The two design choices confirm the decisions of Section~\ref{sec:gvns}. With a random first element the results are of the same quality as with the deterministic start: the full GVNS is better in best value on eight instances and worse on four, and in average value better on 21 and worse on nine, by 0.09\% on average, and none of the three differences is significant (smallest Holm-adjusted $p=0.15$). We therefore keep the deterministic construction. First improvement, on the other hand, is clearly worse. With best improvement the full GVNS is better in best value on 24 instances and worse on one, and in average and worst value better on 32 and 26 instances, respectively; the average differences are 1.07\%, 1.29\% and 1.22\%, and all three are significant ($p<0.001$). The gap grows with the size of the instances, from 0.39\% in average value for $n=1000$ to 2.19\% for $n=10{,}000$, and first improvement also needs more time to reach its best solutions (22.5 against 19.6\,s). A plausible explanation is that the first improving swap usually raises the nearest-neighbor distances only a little, so that the descent ends in poorer local optima, while a full scan of the neighborhood is cheap because most candidates are rejected early.

\section{Discussion}\label{sec:disc}

The results suggest four observations. First, the local search is the main source of solution quality. The VND removes only critical elements and evaluates a swap with $O(k)$ distance computations and early rejection, so it can afford best improvement over the whole neighborhood even for $n=10^5$; first improvement is worse by more than 1\% in all three values (Section~\ref{sec:exp-abl}). The leximin order lets the search make progress on plateaus where the diversity does not change. This is why GVNS matches Advanced-PTS in best values on the synthetic instances, is better on the large real-world instances, and is clearly better than PTS1 on the larger synthetic instances, although it uses no memory of visited solutions.

Second, the comparison with Advanced-PTS depends on the size of the instances. The weak point of GVNS is the spread between runs on medium-sized instances: with $n=500$ and $n=1000$ Advanced-PTS reaches its best value in almost every run, while GVNS ends some runs in slightly worse local optima. With $n=10{,}000$ the difference disappears, and on the Adult instances GVNS is better in all three values. A plausible explanation is that an iteration of GVNS becomes relatively cheaper as $n$ grows, because only critical elements are removed and most candidate swaps are rejected early, so that within the same time limit GVNS explores more of the search space on large instances. The restart mechanism reduces this spread considerably, but does not remove it. Advanced-PTS uses strategic oscillation and elite solutions, and PTS1 uses a tabu list and a frequency memory, to move away from regions already visited, while GVNS only uses random shakes. A memory of this kind, kept in $O(n)$ space, is an obvious extension.

Third, the advantage over PTS1 depends on whether $m$ divides $k$. On the 27 synthetic instances with $n\ge 500$ where it does, the mean gain in average value is 0.45\%, while on the other 33 instances it is 0.09\%. On the latter the group sizes can change, but the shaking never changes them and the VND changes them only through single moves in $\Nc$. A shaking step that also moves places between groups, or a VND order that starts with $\Nc$, may help on these instances.

Fourth, and most important for applications, GVNS scales. Its memory grows linearly with $n$ and stays below 70\,MB even with eight parallel runs on $10^5$ elements, so it runs on any computer, while the matrix-based codes are limited to about $10^4$ elements on ordinary hardware. Beyond this limit the tabu searches need a server with tens of gigabytes of memory. On the Adult data, the only instances of this size for which results of Advanced-PTS are available, GVNS run on a laptop is better than Advanced-PTS run on a server in all three values, and it improves on the approximation algorithm FMMD-S by 13\% there and by 25\% on the large synthetic instances. On these instances the best value is typically reached in the second half of the time limit, so GVNS can also be used as an anytime method: it returns a feasible solution after the construction and keeps improving it as long as time allows.

\section{Conclusions}\label{sec:concl}

We proposed a general variable neighborhood search for the fair max--min diversity problem. The local search is a VND over two swap neighborhoods, within groups and between groups, that remove only critical elements and keep the group bounds satisfied. Solutions are compared by the sorted vector of nearest-neighbor distances, moves are evaluated incrementally with early rejection, and distances are computed from the attributes, so the method needs $O(nD)$ memory. A restart from a perturbed copy of the best solution makes the search robust after it stalls.

On the 80 synthetic benchmark instances GVNS found better best values than PTS1 on 24 instances and a worse one on a single instance, and better average values on 23 instances against 18. Compared with the published results of Advanced-PTS, the best method published so far, GVNS found a better best value on 19 of the 95 benchmark instances and a worse one on nine, a significant difference. The comparison depends on the size of the instances: Advanced-PTS is more stable in average and worst values on the instances with 500 and 1000 elements, no significant difference remains with 10{,}000 elements, and on the real-world Adult instances with 48{,}842 elements GVNS is significantly better in best, average and worst values, faster, and improves the best known values of ten of the 15 instances; three more new best known values were found on synthetic instances. With 10{,}000 elements GVNS needs 5\,MB instead of 1.5\,GB. It solved the 15 Adult instances and 40 new instances with up to 100{,}000 elements on a laptop, with less than 70\,MB, where the tabu search codes would need 35 to 149\,GB, and its solutions were 13\% and 25\% better than those of FMMD-S. An ablation study showed that the restart mechanism is responsible for the gain in average and worst values, while the adaptive shaking has no measurable effect, that best improvement in the VND is clearly better than first improvement, and that a random first element in the construction brings no gain.

Several directions remain open. A memory of visited solutions, kept in linear space, could reduce the spread between runs on medium-sized instances. A shaking that changes the group sizes could help when $m$ does not divide $k$. The parameters were set by hand and could be tuned automatically. Finally, the method can be applied without changes to proportional representation and to looser group bounds, which \citet{Zheng2026} used in their sensitivity analysis, and to other distance functions.


\clearpage
\appendix
\setcounter{table}{0}
\renewcommand{\thetable}{A.\arabic{table}}
\section{Detailed results}\label{app:detail}

Table~\ref{tab:app-syn} gives the results of PTS1 (ten runs), Advanced-PTS (published results of \citet{Zheng2026}, ten runs) and GVNS (24 runs) for each of the 80 synthetic instances. Table~\ref{tab:app-large} gives the results on the 40 large instances.

\begin{landscape}
{\footnotesize
\setlength{\tabcolsep}{3.4pt}
\begin{longtable}{rrrrrrrrrrrrr}
\caption{Results on the synthetic instances. Advanced-PTS: published results of \citet{Zheng2026}. $t$: average time to the best solution of GVNS in seconds.}\label{tab:app-syn}\\
\toprule
 & & & \multicolumn{3}{c}{PTS1} & \multicolumn{3}{c}{Advanced-PTS} & \multicolumn{4}{c}{GVNS} \\
\cmidrule(lr){4-6}\cmidrule(lr){7-9}\cmidrule(lr){10-13}
$n$ & $m$ & $k$ & Best & Avg & Worst & Best & Avg & Worst & Best & Avg & Worst & $t$ \\
\midrule
\endfirsthead
\multicolumn{13}{l}{\small Table~\ref{tab:app-syn} (continued)}\\
\toprule
$n$ & $m$ & $k$ & Best & Avg & Worst & Best & Avg & Worst & Best & Avg & Worst & $t$ \\
\midrule
\endhead
\bottomrule
\endfoot
100 & 2 & 10 & 5.78980 & 5.78980 & 5.78980 & 5.78980 & 5.78980 & 5.78980 & 5.78980 & 5.78980 & 5.78980 & 0.00 \\
100 & 2 & 20 & 3.11240 & 3.11240 & 3.11240 & 3.11240 & 3.11240 & 3.11240 & 3.11240 & 3.11240 & 3.11240 & 0.00 \\
100 & 2 & 30 & 1.85916 & 1.85916 & 1.85916 & 1.85916 & 1.85916 & 1.85916 & 1.85916 & 1.85916 & 1.85916 & 0.00 \\
100 & 2 & 40 & 1.32390 & 1.32390 & 1.32390 & 1.32390 & 1.32390 & 1.32390 & 1.32390 & 1.32390 & 1.32390 & 0.00 \\
100 & 2 & 50 & 0.99864 & 0.99864 & 0.99864 & 0.99864 & 0.99864 & 0.99864 & 0.99864 & 0.99864 & 0.99864 & 0.00 \\
\addlinespace[2pt]
100 & 4 & 10 & 5.78980 & 5.78980 & 5.78980 & 5.78980 & 5.78980 & 5.78980 & 5.78980 & 5.78980 & 5.78980 & 0.00 \\
100 & 4 & 20 & 2.99301 & 2.99301 & 2.99301 & 2.99301 & 2.99301 & 2.99301 & 2.99301 & 2.99301 & 2.99301 & 0.00 \\
100 & 4 & 30 & 1.85916 & 1.85916 & 1.85916 & 1.85916 & 1.85916 & 1.85916 & 1.85916 & 1.85916 & 1.85916 & 0.29 \\
100 & 4 & 40 & 1.32390 & 1.32390 & 1.32390 & 1.32390 & 1.32390 & 1.32390 & 1.32390 & 1.32390 & 1.32390 & 0.01 \\
100 & 4 & 50 & 0.99864 & 0.99864 & 0.99864 & 0.99864 & 0.99864 & 0.99864 & 0.99864 & 0.99864 & 0.99864 & 0.00 \\
\addlinespace[2pt]
100 & 6 & 10 & 5.63921 & 5.63921 & 5.63921 & 5.63921 & 5.63921 & 5.63921 & 5.63921 & 5.63921 & 5.63921 & 0.00 \\
100 & 6 & 20 & 3.11240 & 3.11240 & 3.11240 & 3.11240 & 3.11240 & 3.11240 & 3.11240 & 3.11240 & 3.11240 & 0.00 \\
100 & 6 & 30 & 1.83845 & 1.83845 & 1.83845 & 1.83845 & 1.83845 & 1.83845 & 1.83845 & 1.83845 & 1.83845 & 2.39 \\
100 & 6 & 40 & 1.32390 & 1.32390 & 1.32390 & 1.32390 & 1.32390 & 1.32390 & 1.32390 & 1.32390 & 1.32390 & 0.02 \\
100 & 6 & 50 & 0.99864 & 0.99864 & 0.99864 & 0.99864 & 0.99864 & 0.99864 & 0.99864 & 0.99864 & 0.99864 & 0.00 \\
\addlinespace[2pt]
100 & 8 & 10 & 5.78980 & 5.78980 & 5.78980 & 5.78980 & 5.78980 & 5.78980 & 5.78980 & 5.78980 & 5.78980 & 0.00 \\
100 & 8 & 20 & 2.99301 & 2.99301 & 2.99301 & 2.99301 & 2.99301 & 2.99301 & 2.99301 & 2.99301 & 2.99301 & 0.00 \\
100 & 8 & 30 & 1.85916 & 1.85916 & 1.85916 & 1.85916 & 1.85916 & 1.85916 & 1.85916 & 1.85916 & 1.85916 & 0.00 \\
100 & 8 & 40 & 1.32390 & 1.32390 & 1.32390 & 1.32390 & 1.32390 & 1.32390 & 1.32390 & 1.32390 & 1.32390 & 0.01 \\
100 & 8 & 50 & 0.98103 & 0.98103 & 0.98103 & 0.98103 & 0.98103 & 0.98103 & 0.98103 & 0.98103 & 0.98103 & 0.01 \\
\addlinespace[2pt]
500 & 2 & 10 & 6.69581 & 6.69581 & 6.69581 & 6.69581 & 6.69581 & 6.69581 & 6.69581 & 6.69581 & 6.69581 & 0.00 \\
500 & 2 & 20 & 4.04413 & 4.04413 & 4.04413 & 4.04413 & 4.04413 & 4.04413 & 4.04413 & 4.04413 & 4.04413 & 0.30 \\
500 & 2 & 30 & 2.95279 & 2.95279 & 2.95279 & 2.95279 & 2.95279 & 2.95279 & 2.95279 & 2.95071 & 2.94033 & 4.20 \\
500 & 2 & 40 & 2.32369 & 2.32369 & 2.32369 & 2.32369 & 2.32369 & 2.32369 & 2.32369 & 2.32369 & 2.32369 & 0.30 \\
500 & 2 & 50 & 2.03211 & 2.03211 & 2.03211 & 2.03211 & 2.03211 & 2.03211 & 2.03211 & 2.03151 & 2.03100 & 4.88 \\
\addlinespace[2pt]
500 & 4 & 10 & 6.69581 & 6.69581 & 6.69581 & 6.69581 & 6.69581 & 6.69581 & 6.69581 & 6.69581 & 6.69581 & 0.00 \\
500 & 4 & 20 & 4.04371 & 4.04371 & 4.04371 & 4.04371 & 4.04371 & 4.04371 & 4.04371 & 4.04371 & 4.04371 & 1.34 \\
500 & 4 & 30 & 2.95279 & 2.95279 & 2.95279 & 2.95279 & 2.95279 & 2.95279 & 2.95279 & 2.95279 & 2.95279 & 2.01 \\
500 & 4 & 40 & 2.32369 & 2.32369 & 2.32369 & 2.32369 & 2.32369 & 2.32369 & 2.32369 & 2.32369 & 2.32369 & 0.42 \\
500 & 4 & 50 & 2.03211 & 2.03211 & 2.03211 & 2.03211 & 2.03211 & 2.03211 & 2.03211 & 2.03132 & 2.03100 & 2.60 \\
\addlinespace[2pt]
500 & 6 & 10 & 6.41961 & 6.41961 & 6.41961 & 6.41961 & 6.41961 & 6.41961 & 6.41961 & 6.41961 & 6.41961 & 0.03 \\
500 & 6 & 20 & 4.04413 & 4.04413 & 4.04413 & 4.04413 & 4.04413 & 4.04413 & 4.04413 & 4.04413 & 4.04413 & 0.05 \\
500 & 6 & 30 & 2.95279 & 2.95279 & 2.95279 & 2.95279 & 2.95279 & 2.95279 & 2.95279 & 2.95170 & 2.93970 & 8.83 \\
500 & 6 & 40 & 2.32369 & 2.32369 & 2.32369 & 2.32369 & 2.32369 & 2.32369 & 2.32369 & 2.32369 & 2.32369 & 0.20 \\
500 & 6 & 50 & 2.03100 & 2.03100 & 2.03100 & 2.03211 & 2.03211 & 2.03211 & 2.03211 & 2.02999 & 2.00459 & 8.97 \\
\addlinespace[2pt]
500 & 8 & 10 & 6.69581 & 6.69581 & 6.69581 & 6.69581 & 6.69581 & 6.69581 & 6.69581 & 6.69581 & 6.69581 & 0.30 \\
500 & 8 & 20 & 4.04413 & 4.04413 & 4.04413 & 4.04413 & 4.04413 & 4.04413 & 4.04413 & 4.04413 & 4.04413 & 0.15 \\
500 & 8 & 30 & 2.95279 & 2.95279 & 2.95279 & 2.95279 & 2.95279 & 2.95279 & 2.95279 & 2.95123 & 2.94033 & 7.25 \\
500 & 8 & 40 & 2.31168 & 2.30838 & 2.30334 & 2.32369 & 2.32369 & 2.32369 & 2.32369 & 2.32340 & 2.31676 & 7.45 \\
500 & 8 & 50 & 2.00459 & 2.00226 & 1.99306 & 2.03100 & 2.03100 & 2.03100 & 2.03100 & 2.02340 & 1.99306 & 13.93 \\
\addlinespace[2pt]
1000 & 2 & 10 & 6.54537 & 6.54537 & 6.54537 & 6.54537 & 6.54537 & 6.54537 & 6.54537 & 6.54537 & 6.54537 & 0.09 \\
1000 & 2 & 20 & 4.14232 & 4.14232 & 4.14232 & 4.14232 & 4.14232 & 4.14232 & 4.14232 & 4.14232 & 4.14232 & 1.42 \\
1000 & 2 & 30 & 3.10332 & 3.09776 & 3.09611 & 3.10332 & 3.10177 & 3.10074 & 3.10332 & 3.09748 & 3.09611 & 5.30 \\
1000 & 2 & 40 & 2.58796 & 2.58793 & 2.58767 & 2.58857 & 2.58857 & 2.58857 & 2.58857 & 2.58806 & 2.58796 & 16.47 \\
1000 & 2 & 50 & 2.21386 & 2.20656 & 2.19568 & 2.21386 & 2.21386 & 2.21386 & 2.21386 & 2.20323 & 2.19568 & 29.56 \\
\addlinespace[2pt]
1000 & 4 & 10 & 6.54537 & 6.54537 & 6.54537 & 6.54537 & 6.54537 & 6.54537 & 6.54537 & 6.54537 & 6.54537 & 0.02 \\
1000 & 4 & 20 & 4.14232 & 4.12704 & 4.12255 & 4.14232 & 4.14232 & 4.14232 & 4.14232 & 4.14150 & 4.12255 & 11.68 \\
1000 & 4 & 30 & 3.10332 & 3.09776 & 3.09611 & 3.10332 & 3.10203 & 3.10074 & 3.10332 & 3.09718 & 3.09611 & 4.89 \\
1000 & 4 & 40 & 2.57362 & 2.54256 & 2.52074 & 2.58857 & 2.58857 & 2.58857 & 2.58857 & 2.58168 & 2.52074 & 19.54 \\
1000 & 4 & 50 & 2.21386 & 2.20357 & 2.19568 & 2.21386 & 2.21386 & 2.21386 & 2.21386 & 2.19727 & 2.18457 & 16.44 \\
\addlinespace[2pt]
1000 & 6 & 10 & 6.54537 & 6.54537 & 6.54537 & 6.54537 & 6.54537 & 6.54537 & 6.54537 & 6.54537 & 6.54537 & 0.04 \\
1000 & 6 & 20 & 4.14232 & 4.14232 & 4.14232 & 4.14232 & 4.14232 & 4.14232 & 4.14232 & 4.14232 & 4.14232 & 2.58 \\
1000 & 6 & 30 & 3.09611 & 3.08333 & 3.05259 & 3.10332 & 3.09683 & 3.09611 & 3.09611 & 3.09611 & 3.09611 & 3.31 \\
1000 & 6 & 40 & 2.54530 & 2.52907 & 2.50933 & 2.58857 & 2.58857 & 2.58857 & 2.58857 & 2.57149 & 2.50933 & 31.53 \\
1000 & 6 & 50 & 2.20599 & 2.18346 & 2.15714 & 2.21386 & 2.21386 & 2.21386 & 2.21386 & 2.19540 & 2.15008 & 26.64 \\
\addlinespace[2pt]
1000 & 8 & 10 & 6.54537 & 6.54537 & 6.54537 & 6.54537 & 6.54537 & 6.54537 & 6.54537 & 6.54537 & 6.54537 & 0.07 \\
1000 & 8 & 20 & 4.12454 & 4.12291 & 4.11818 & 4.12454 & 4.12454 & 4.12454 & 4.12454 & 4.12412 & 4.12255 & 14.61 \\
1000 & 8 & 30 & 3.10074 & 3.09704 & 3.09611 & 3.10074 & 3.10028 & 3.09611 & 3.09611 & 3.09611 & 3.09611 & 2.21 \\
1000 & 8 & 40 & 2.48807 & 2.46565 & 2.44404 & 2.58857 & 2.58839 & 2.58796 & 2.58796 & 2.55851 & 2.49864 & 34.45 \\
1000 & 8 & 50 & 2.17209 & 2.15475 & 2.15008 & 2.21386 & 2.21382 & 2.21349 & 2.19568 & 2.16516 & 2.14998 & 26.93 \\
\addlinespace[2pt]
10{,}000 & 2 & 10 & 7.45207 & 7.45207 & 7.45207 & 7.45207 & 7.37267 & 7.36385 & 7.45207 & 7.38590 & 7.36385 & 4.88 \\
10{,}000 & 2 & 20 & 4.87050 & 4.84444 & 4.80706 & 4.89990 & 4.85227 & 4.75544 & 4.89990 & 4.87438 & 4.80055 & 29.44 \\
10{,}000 & 2 & 30 & 3.75130 & 3.73381 & 3.69185 & 3.75130 & 3.69697 & 3.60770 & 3.76193 & 3.74289 & 3.68208 & 31.20 \\
10{,}000 & 2 & 40 & 3.13352 & 3.10625 & 3.08426 & 3.13451 & 3.09805 & 3.07630 & 3.15718 & 3.11648 & 3.08026 & 31.47 \\
10{,}000 & 2 & 50 & 2.69019 & 2.68456 & 2.67228 & 2.71645 & 2.67352 & 2.62733 & 2.70680 & 2.68571 & 2.62733 & 34.80 \\
\addlinespace[2pt]
10{,}000 & 4 & 10 & 7.45207 & 7.45207 & 7.45207 & 7.45207 & 7.37267 & 7.36385 & 7.45207 & 7.43001 & 7.36385 & 17.17 \\
10{,}000 & 4 & 20 & 4.81413 & 4.77294 & 4.72168 & 4.89990 & 4.83841 & 4.74565 & 4.89990 & 4.85587 & 4.72442 & 30.29 \\
10{,}000 & 4 & 30 & 3.75130 & 3.73844 & 3.67534 & 3.75130 & 3.72354 & 3.67534 & 3.76408 & 3.74633 & 3.68853 & 23.27 \\
10{,}000 & 4 & 40 & 3.08964 & 3.08010 & 3.06333 & 3.15718 & 3.10584 & 3.04915 & 3.14694 & 3.09549 & 3.02760 & 25.71 \\
10{,}000 & 4 & 50 & 2.72888 & 2.69284 & 2.66609 & 2.71019 & 2.67923 & 2.64591 & 2.72888 & 2.68699 & 2.66443 & 34.27 \\
\addlinespace[2pt]
10{,}000 & 6 & 10 & 7.45207 & 7.45207 & 7.45207 & 7.45207 & 7.45207 & 7.45207 & 7.45207 & 7.45207 & 7.45207 & 8.04 \\
10{,}000 & 6 & 20 & 4.86964 & 4.82662 & 4.77424 & 4.86547 & 4.82151 & 4.70931 & 4.89990 & 4.84020 & 4.70931 & 28.20 \\
10{,}000 & 6 & 30 & 3.65039 & 3.60711 & 3.58585 & 3.75130 & 3.67782 & 3.59148 & 3.75130 & 3.65854 & 3.58585 & 31.19 \\
10{,}000 & 6 & 40 & 3.14791 & 3.12462 & 3.09579 & 3.17277 & 3.12141 & 3.08026 & 3.16061 & 3.11829 & 3.08026 & 35.07 \\
10{,}000 & 6 & 50 & 2.68333 & 2.67466 & 2.65841 & 2.72888 & 2.68221 & 2.64223 & 2.69971 & 2.67069 & 2.63392 & 30.13 \\
\addlinespace[2pt]
10{,}000 & 8 & 10 & 7.45207 & 7.45207 & 7.45207 & 7.45207 & 7.42560 & 7.36385 & 7.45207 & 7.40060 & 7.36385 & 13.40 \\
10{,}000 & 8 & 20 & 4.87050 & 4.85634 & 4.83242 & 4.87050 & 4.84256 & 4.75978 & 4.89990 & 4.86057 & 4.78732 & 29.22 \\
10{,}000 & 8 & 30 & 3.73718 & 3.69298 & 3.67534 & 3.73506 & 3.67569 & 3.59250 & 3.75130 & 3.71711 & 3.64151 & 34.80 \\
10{,}000 & 8 & 40 & 3.03035 & 2.99615 & 2.96503 & 3.13176 & 3.09357 & 3.03035 & 3.11827 & 3.05105 & 2.95824 & 31.87 \\
10{,}000 & 8 & 50 & 2.69019 & 2.66626 & 2.63572 & 2.69019 & 2.67558 & 2.65710 & 2.72045 & 2.66310 & 2.61769 & 33.27 \\
\end{longtable}
}
\end{landscape}

{\small
\setlength{\tabcolsep}{3.1pt}
\begin{longtable}{rrrrrrrrrr}
\caption{Results on the large instances. FMMD-S $t$: CPU time of the original code in seconds (Linux server); GVNS $t$: average time to the best solution in seconds.}\label{tab:app-large}\\
\toprule
 & & & Greedy & \multicolumn{2}{c}{FMMD-S} & \multicolumn{4}{c}{GVNS} \\
\cmidrule(lr){4-4}\cmidrule(lr){5-6}\cmidrule(lr){7-10}
$n$ & $m$ & $k$ & Value & Value & $t$ & Best & Avg & Worst & $t$ \\
\midrule
\endfirsthead
\multicolumn{10}{l}{\small Table~\ref{tab:app-large} (continued)}\\
\toprule
$n$ & $m$ & $k$ & Value & Value & $t$ & Best & Avg & Worst & $t$ \\
\midrule
\endhead
\bottomrule
\endfoot
50{,}000 & 2 & 10 & 6.00781 & 6.41362 & 3.9 & 7.61213 & 7.60603 & 7.57552 & 60.8 \\
50{,}000 & 2 & 20 & 3.88569 & 3.89630 & 8.0 & 5.06250 & 5.05899 & 5.05429 & 279.5 \\
50{,}000 & 2 & 30 & 3.08463 & 3.08463 & 12.5 & 3.82270 & 3.80157 & 3.77402 & 290.5 \\
50{,}000 & 2 & 40 & 2.52554 & 2.55746 & 15.0 & 3.29423 & 3.25919 & 3.20042 & 390.1 \\
50{,}000 & 2 & 50 & 2.17910 & 2.19881 & 20.8 & 2.85920 & 2.81397 & 2.77677 & 311.3 \\
\addlinespace[2pt]
50{,}000 & 4 & 10 & 6.00781 & 6.41362 & 3.6 & 7.57552 & 7.57552 & 7.57552 & 19.8 \\
50{,}000 & 4 & 20 & 3.87836 & 3.88569 & 8.1 & 5.05786 & 5.04328 & 4.94844 & 202.5 \\
50{,}000 & 4 & 30 & 2.84312 & 3.08476 & 13.5 & 3.82470 & 3.80983 & 3.77901 & 222.5 \\
50{,}000 & 4 & 40 & 2.38718 & 2.55746 & 15.4 & 3.30328 & 3.24000 & 3.14974 & 273.6 \\
50{,}000 & 4 & 50 & 2.15687 & 2.19896 & 21.6 & 2.84996 & 2.81794 & 2.78105 & 302.4 \\
\addlinespace[2pt]
50{,}000 & 6 & 10 & 6.12744 & 6.32355 & 5.0 & 7.61213 & 7.59535 & 7.57552 & 70.7 \\
50{,}000 & 6 & 20 & 3.88569 & 3.88569 & 7.9 & 5.05786 & 5.05520 & 5.05115 & 193.3 \\
50{,}000 & 6 & 30 & 2.94879 & 3.08463 & 12.5 & 3.82270 & 3.77751 & 3.74777 & 276.0 \\
50{,}000 & 6 & 40 & 2.46777 & 2.55846 & 15.7 & 3.29412 & 3.25002 & 3.19248 & 352.4 \\
50{,}000 & 6 & 50 & 2.10489 & 2.20177 & 21.0 & 2.84996 & 2.81451 & 2.76311 & 316.9 \\
\addlinespace[2pt]
50{,}000 & 8 & 10 & 5.63391 & 6.30162 & 3.8 & 7.61213 & 7.60908 & 7.57552 & 110.5 \\
50{,}000 & 8 & 20 & 3.85435 & 3.94827 & 8.9 & 5.05786 & 5.03877 & 4.97754 & 309.4 \\
50{,}000 & 8 & 30 & 2.94879 & 3.11411 & 13.8 & 3.82270 & 3.80429 & 3.75878 & 244.8 \\
50{,}000 & 8 & 40 & 2.32365 & 2.56981 & 16.4 & 3.24016 & 3.19161 & 3.13593 & 338.8 \\
50{,}000 & 8 & 50 & 2.07378 & 2.20660 & 22.0 & 2.83914 & 2.80751 & 2.73752 & 347.6 \\
\addlinespace[2pt]
100{,}000 & 2 & 10 & 5.63649 & 5.63757 & 8.5 & 7.57568 & 7.57317 & 7.57281 & 58.5 \\
100{,}000 & 2 & 20 & 4.09943 & 4.11331 & 16.0 & 5.04223 & 4.98095 & 4.91253 & 300.5 \\
100{,}000 & 2 & 30 & 3.15914 & 3.17090 & 23.6 & 3.92944 & 3.89400 & 3.85896 & 299.9 \\
100{,}000 & 2 & 40 & 2.63834 & 2.68049 & 30.4 & 3.32857 & 3.27399 & 3.23245 & 358.6 \\
100{,}000 & 2 & 50 & 2.31236 & 2.31382 & 40.5 & 2.87640 & 2.84852 & 2.80490 & 402.9 \\
\addlinespace[2pt]
100{,}000 & 4 & 10 & 5.63757 & 6.23569 & 7.8 & 7.57568 & 7.57364 & 7.57281 & 160.6 \\
100{,}000 & 4 & 20 & 4.11331 & 4.11331 & 16.9 & 5.02985 & 4.94910 & 4.91328 & 400.1 \\
100{,}000 & 4 & 30 & 3.11127 & 3.22421 & 26.1 & 3.94023 & 3.90702 & 3.86679 & 336.8 \\
100{,}000 & 4 & 40 & 2.64119 & 2.66373 & 34.6 & 3.30485 & 3.25918 & 3.20000 & 336.8 \\
100{,}000 & 4 & 50 & 2.31382 & 2.32519 & 40.3 & 2.86890 & 2.84612 & 2.80897 & 378.2 \\
\addlinespace[2pt]
100{,}000 & 6 & 10 & 5.61449 & 6.62679 & 8.0 & 7.56446 & 7.56446 & 7.56446 & 55.2 \\
100{,}000 & 6 & 20 & 4.04995 & 4.13080 & 17.5 & 5.04223 & 4.95274 & 4.91446 & 348.6 \\
100{,}000 & 6 & 30 & 2.95659 & 3.18176 & 25.8 & 3.91394 & 3.87709 & 3.82966 & 287.7 \\
100{,}000 & 6 & 40 & 2.56044 & 2.66351 & 32.3 & 3.32443 & 3.28044 & 3.24840 & 292.9 \\
100{,}000 & 6 & 50 & 2.27871 & 2.31975 & 41.7 & 2.87956 & 2.85066 & 2.81241 & 392.6 \\
\addlinespace[2pt]
100{,}000 & 8 & 10 & 5.61449 & 6.04540 & 7.8 & 7.56492 & 7.55314 & 7.44010 & 300.3 \\
100{,}000 & 8 & 20 & 3.96274 & 4.12972 & 15.3 & 5.04223 & 4.94669 & 4.91953 & 288.7 \\
100{,}000 & 8 & 30 & 3.04850 & 3.18943 & 27.1 & 3.92551 & 3.90553 & 3.85896 & 369.0 \\
100{,}000 & 8 & 40 & 2.63102 & 2.66056 & 32.9 & 3.29914 & 3.24488 & 3.21381 & 311.4 \\
100{,}000 & 8 & 50 & 2.23500 & 2.31859 & 39.5 & 2.85903 & 2.83605 & 2.79208 & 343.7 \\
\end{longtable}
}

\end{document}